\documentclass[11pt,a4paper]{article}
\usepackage{fullpage}
\usepackage[utf8]{inputenc}
\usepackage{amsmath}
\usepackage{amsfonts}
\usepackage{amsthm}
\usepackage{algorithm} 
\usepackage[noend]{algpseudocode}
\usepackage{amssymb}
\usepackage{bbm}
\usepackage{graphicx}
\usepackage[style=numeric,isbn = false, url = false, eprint = false, date = year, maxbibnames=99]{biblatex}
\usepackage{tikz}
\usepackage{pgfplots}
\usetikzlibrary{positioning}
\usetikzlibrary{arrows, arrows.meta, bending}
\usepackage{caption}
\usepackage{subcaption}
\usepackage{subfig}
\usepackage{mdframed}
\usepackage{fancyhdr}
\usepackage{ifpdf}
\usepackage{titling,authblk}
\usepackage{multirow,bigdelim}
\usepackage{stix}
\usepackage{thmtools}
\usepackage[export]{adjustbox}

\RequireBibliographyStyle{numeric}

\newcommand{\ie}{i.\,e., }
\newcommand{\goodset}{K}
\newcommand{\cut}{F}
\newcommand{\matchingcolor}{red}
\newcommand{\thickedge}{ultra thick}
\newcommand{\blockingcolor}{blue}
\newcommand{\zerocolor}{black}

\newtheorem{thm}{Theorem}[section]
\newtheorem{lem}[thm]{Lemma}

\newtheorem{claim}[thm]{Claim}
\newtheorem{obs}[thm]{Observation}
\newtheorem{cor}[thm]{Corollary}

\newtheorem{defn}[thm]{Definition}

\newmdtheoremenv{prob}[thm]{Problem}

\newenvironment{claimproof}[1][Proof of Claim]{\begin{proof}[#1]}{\end{proof}}

\title{
	How to secure general acceptance for a matching? -  \\
	Inverse Popular Matchings}
\author[1,2]{Erika Bérczi-Kovács}
\author[2]{Eszter Szabó}
\affil[1]{HUN-REN–ELTE Egerváry Research Group on Combinatorial Optimization}
\affil[2]{Department of Operations Research, E\"otv\"os Lor\'and University, Budapest, Hungary.}
\date{\vspace{-5ex}}
\begin{document}
	
	\maketitle
	
	\begin{quote}
		{\bfseries Abstract:}
		Inverse optimization problems focus on minimizing the adjustments made to the input data to achieve a desired outcome.
		Popular matchings are relaxations of stable matchings that prioritize the overall welfare of society over individual preferences. 
		In this work, we aim to determine a minimum cost set of nodes in order to make a given matching popular by updating preferences at the chosen set. We show that the problem is NP-hard, even if the input matching is perfect or the graph is bipartite. If the desired matching is maximum size in the graph, we present a polynomial time algorithm to determine this minimum in bipartite graphs, and provide a dual characterization. 
	\end{quote}
	\begin{quote}
	\end{quote}
	\vspace{5mm}

\section{Introduction}	
	
	Inverse optimization refers to a methodology that operates in opposition to conventional mathematical optimization techniques. It focuses on minimizing changes to the input data to obtain a desired outcome (see \cite{inverse}, \cite{inverse_survey}). Inverse optimization approaches are often applied in practical scenarios. 
	For instance, they
	are applicable to examining market outcomes, such as reconstructing the electricity grid layout based on locational marginal prices \cite{inverse_app_electricity} or determining competitive retail locations \cite{inverse_app_retail_loc}.  
	The application of inverse optimization methods extends to vehicle routing problems \cite{inverse_app_vehiclerouting}, forecasting the total power output of an electric vehicle fleet \cite{inverse_app_forecasting}, estimating schedule preferences \cite{inverse_app_estimation}, and studying household activity patterns \cite{inverse_app_householdpatterns}.
	
	In this paper, we investigate the question of how to make a given matching "acceptable" for most of the participants if preferences are given. 
	Matching problems with preferences are frequently encountered in daily life, such as medical match \cite{medical_match}, school choice \cite{school_choice} or organ donation \cite{organ_donation}, and several algorithms have been developed \cite{Manlove}. We can define the fairness of a matching in different ways. A classic approach is stable marriage introduced by Gale and Shapley \cite{Gale-Shapley}.
	However, stability can sometimes be overly restrictive and prioritize individual needs over collective well-being. 
	In this paper, we consider inverse optimization related to a relaxed version of stability representing the common good, called popularity (see \cite{popular_survey} for a survey). 
	No matching can beat a popular matching in a one-on-one election. In other words, no fewer people prefer a popular matching over any other matching.
	The concept of popularity was introduced by  G{\"a}rdenfors \cite{Popularity_introduced}.
	There are situations in the stable roommates problem where a stable matching does not exist, but a popular one can be provided \cite{no_stabil_but_pop}. It is known that every stable matching is a minimum size popular matching \cite{popularity_characterization}. 
	In a bipartite graph, a maximum-size popular matching can be computed in $\mathcal{O}(mn_0)$ time, where $m$ is the number of edges and $n_0$ is the size of the smaller partition~\cite{max_size_pop_in_bipartite}. However, in a general graph, determining whether a popular matching exists is an NP-complete problem \cite{np_hard}.
	
	We aim to modify the preferences "as little as possible" to make a given matching popular. There are several definitions for the phrase "as little as possible". 
	In the situations that interest us, the desired result may already be predetermined, and the objective is to ensure its acceptance by most of the participants. 
	To achieve this, some individuals can be influenced by bribes, and we aim to determine the minimum total cost of the needed bribes.
	More precisely, the Inverse Popular Matching problem \footnote{
		It can be found under a different name in the  literature, specifically the Popular Roommates problem, as referenced in \cite{popularroommates}.
		
	} involves a graph containing strict preference lists on each node and a predetermined matching. Our goal is to minimize the total cost of the nodes that need to modify their preferences in order to make the input matching popular with the updated preference lists. 
	As for the stable variant, it was proven in \cite{inverse_stabil2} that the Inverse Stable Roommates problem is equivalent to the minimum vertex cover problem and can be solved in polynomial time for bipartite graphs. 
	However, there are instances where it is enough to change one preference list to make a given matching popular, while we need to modify the preferences at every third node of the graph to make the same matching stable.

	Section \ref{sec:problem_def} outlines more details about the Inverse Popular Matching problem. 
	In Section \ref{sec:non-bipartite}, we show that the Inverse Popular Matching problem is NP-hard. In reality, we establish a stronger proposition, stating that the problem is NP-hard, even if the input matching is perfect and the cost function is $c\equiv 1$.
	We demonstrate in Section \ref{sec:bipartite_with_nonmax} that the problem is also NP-hard in bipartite graphs with uniform cost function, moreover, even when the maximum degree is bounded by $7$.
	Finally, Section \ref{sec:bipartite_with_maximal} focuses on the case when the graph is bipartite and the input matching is of maximum size within the graph. In this scenario, we present a polynomial time algorithm that can determine the minimum cost of the nodes requiring preference modifications in Section \ref{subsec:alg_for_max}. Moreover, we provide a minmax characterization of these optimal modifications in Section \ref{subsec:minmax}. 
	
	\textbf{Previous work}
	\\
	Several studies have examined inverse optimization related to preference changes in stable matching problems. 
	One of them is to improve the man-optimal stable matching by changing at most $k$ men's preference lists "as little as possible" \cite{inverse_stabil3}. A man-optimal stable matching is improved if the sum of the partner ranks is increased and every man obtains a partner who is at least as favourable as in the original man-optimal matching. Inoshita et al.\ presented polynomial time algorithms for both the optimization and decision variants of this problem. 
	Boehmer et al.\ examined preference modifications in bipartite graphs to obtain a desired outcome, such as making a fixed matching stable or ensuring a fixed matching is the only stable one or finding a stable matching with fixed edges \cite{inverse_stabil2}. They investigated different versions of this problem by employing various manipulative actions, identifying polynomial time solvable cases and NP-hard instances. 
	Bérczi et al. examined different modifications in the stable roommates problem, such as deleting nodes and extending preference lists to ensure that the remaining graph admits a stable matching \cite{inverse_stabil1}. Moreover, they investigated the problem of modifying the preferences as little as possible to make a fixed matching stable using the $l_1$-norm. They showed that the problem is NP-hard in roommates instances and polynomial-time solvable in bipartite graphs. We are not aware of any similar result to the ones above with preference changes in popular matching problems.
	
	\section{Inverse Popular Matching Problem} \label{sec:problem_def}
	
	Let $G=(V,E)$ be an undirected graph and let us denote the neighbours of $u$ by $N(u)$ for any vertex $u\in V$. Let $c:V\rightarrow \mathbb{N}$ be a cost function. For a set of nodes $N\subseteq V$, we define the cost of $N$ as the sum of the cost  of the elements within the subset, \ie $c(N)$ is equal to $\sum_{v\in N}c(v)$. Let $<_u$ be a linear order on $N(u)\cup \{\emptyset\}$, called the \textbf{preference list} of the node for any $u\in V$. We assume that $\emptyset$ is the least preferred element for any $u\in V$. A pair $(G, <)$ is called an \textbf{instance of the Popular Matching problem}.
	\\
	For a matching $M$, we denote the pair of $u$ by $M(u)$. If $u$ is an unmatched node in $M$, then $M(u)=\emptyset$. A node $u$ prefers matching $M$ over $M'$ if $M'(u)<_{u}M(u)$. 
	
	\begin{defn}
		Let $(G, <)$ be an instance of the Popular Matching problem. A matching $M$ is called \textbf{more popular} than $M'$ if there are more nodes that prefer $M$ over $M'$ than those preferring $M'$ over $M$.
		A matching $M$ is called \textbf{popular} if no other matching is more popular than $M$.
	\end{defn}
	
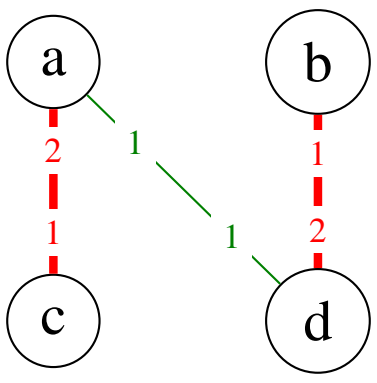
\begin{figure}
		\centering
		\begin{tikzpicture}[scale=1, transform shape,  main/.style = {draw, circle}]
			\node[main] (1) {a}; 
			\node[main] (2)  [right of=1, right=4mm] {b}; 
			\node[main] (3) [below of=1, below=4mm] {c}; 
			\node[main] (4) [right of=3, right=4mm] {d}; 
			
			\draw[red, \thickedge] (1) -- (3) node[near start, fill=white, scale=0.6] {2} 
			node[near end, fill=white, scale=0.6] {1};;
			\draw[red, \thickedge] (2) -- (4) node[near start, fill=white, scale=0.6] {1} 
			node[near end, fill=white, scale=0.6] {2};;
			\draw[black!50!green] (1) -- (4) node[near start, fill=white, scale=0.6] {1} 
			node[near end, fill=white, scale=0.6] {1};;
		\end{tikzpicture} 	
		\caption{An example of a graph with a popular matching that is not stable. The red and green matchings are both popular; however, only the green matching is stable. On the edges, the number close to a vertex indicates the preference that vertex assigns to the other vertex connected by the edge. Lower numbers indicate a more preferred position.}
		\label{fig:popbutnotstable}
	\end{figure}

	Let us note that a popular matching is not necessarily stable (see Fig. \ref{fig:popbutnotstable}). 
	
	Our aim is to modify preference lists with minimum cost in order to make a predetermined matching popular. 
	
	\begin{defn}
		Let $(G, <)$ be an instance of the Popular Matching problem with a fixed matching $M$. 
		A set of nodes $N$ is called \textbf{eliminative} if it is possible to change the preference lists of the nodes within $N$, such that $M$ becomes popular.
	\end{defn}
	
	\begin{prob}[\textbf{Inverse Popular Matching problem}]\label{prob:inverse_roommates}
		Graph $G=(V,E)$, matching $M\subseteq E$,  preference list $<_u$ for each $u\in V$ and a positive cost function $c:V\rightarrow \mathbb{N}$. \\
		Find a minimum cost eliminative set, \ie an eliminative set $N$ minimizing 
		\begin{equation*}
			\sum_{v\in N} c(v).
		\end{equation*}
	\end{prob}
	
	Note that if $v<_{u}M(u)$ and  $v'<_{u}M(u)$, the relation between $v$ and $v'$ does not influence the solution to Problem \ref{prob:inverse_roommates}. Thus, we have the followings. 
	
	\begin{obs}\label{obs:no_unmatched_and_matchingfavourite}
		A minimal eliminative set with respect to containment does not contain an unmatched node or a node where the matching edge is originally the most preferred.
	\end{obs}
	
	\begin{obs}\label{obs:changing_a_preference_list_means}
		Changing a preference list of a matched node can be assumed to position the matching edge $vM(v)$ as the most preferred edge of $v$.
	\end{obs}
	
	With respect to the matching $M$, the following edge categories can be defined. 
	
	\begin{defn}
		An edge $uv\in E$ is called \\
		\hspace*{\fill}
		$\left\{\def\arraystretch{1}
		\begin{tabular}{@{}l@{\quad}l@{}}
			& 	a \textbf{negative edge} if $v<_{u}M(u)$ and $u<_{v}M(v)$. \\
			& a \textbf{zero edge} if exactly one of the following holds $M(u)<_{u}v$ or $M(v)<_{v}u$. \\
			& a \textbf{blocking edge} if $M(u)<_{u}v$ and $M(v)<_{v}u$. 
		\end{tabular}
		\right.$
	\end{defn}
	
	A path in a graph is a sequence of nodes $\langle v_1, v_2 \dots v_k \rangle$, where $v_i\neq v_j$ and $v_iv_{i+1}\in E$ for any $i, j\in \{1,2\dots k\}$, $i\neq j$. For a matching $M$, an \textbf{alternating path} is a path whose edges belong alternately to the matching and not to the matching.
	
	We will use the following characterization of popularity proven by Huang and Kavitha \cite{popularity_characterization}. 
	\begin{thm}[Huang and Kavitha]\label{thm:popularity_characterization}
		Let $(G, <)$ be an instance of the Popular Matching problem, and $M$ be a matching in the graph. 
		Let $G_M$ be the graph obtained from $G$ by deleting all negative edges.
		The matching $M$ is popular if and only if $G_M$ does not contain
		any of the following structures:
		\begin{enumerate}
			\item an alternating cycle with a blocking edge,
			\item an alternating path connecting two disjoint blocking edges,
			\item an alternating path connecting a blocking edge with an unmatched node.
		\end{enumerate}
	\end{thm}
	\begin{proof}[Short proof]
		If a graph contains one of the above structures, we obtain a more popular matching by swapping edges along that structure. Thus, the matching $M$ is not popular. For the other direction, let us suppose that there is a matching $ M ' $ in the graph that is more popular than $ M $. In other words, more nodes prefer $M'$ over $M$. Therefore,  there is at least one connected component of the graph $(V, M\cup M')$, where more nodes prefer $M'$ over $M$. Then, this component has one of the structures described in the statement of the Theorem. 
	\end{proof}
	
	The structures in Theorem \ref{thm:popularity_characterization} are called \textbf{blocking structures}. By Theorem \ref{thm:popularity_characterization},  eliminative sets are those that eliminate all the blocking structures in the graph.  
	Thus, in the remainder of this paper, our goal is to find a minimum cost set of nodes that eliminates all blocking structures.
	
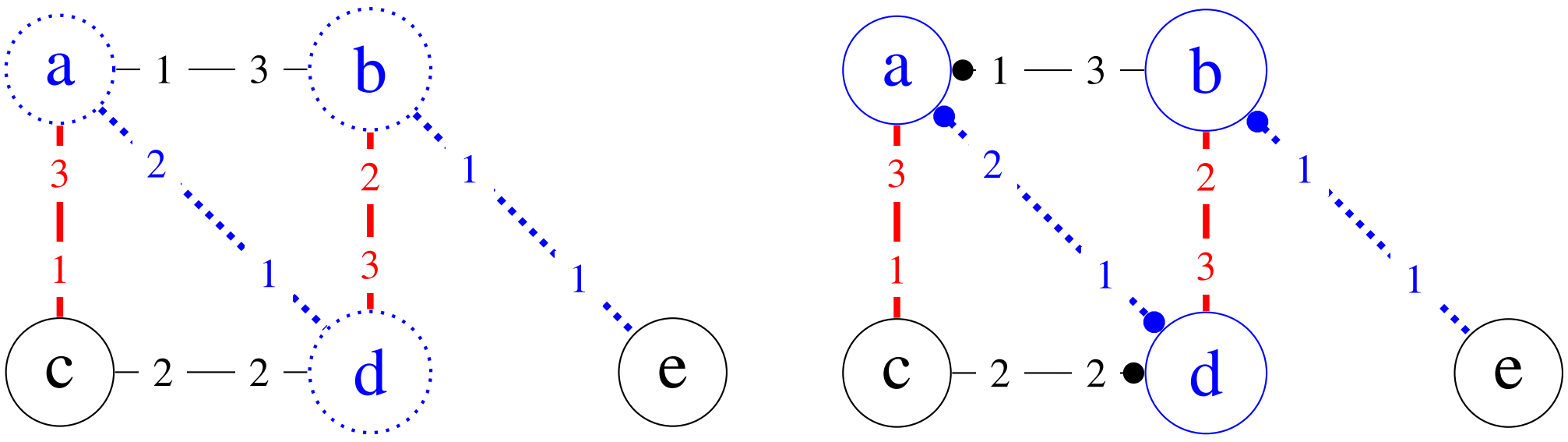
\begin{figure}
		\begin{subfigure}[b]{.50\textwidth}
			\centering
			\begin{tikzpicture}[scale=1.5, transform shape,  main/.style = {draw, circle}]
				\node[main, \blockingcolor, dotted, thick] (1) {a}; 
				\node[main, \blockingcolor, dotted, thick] (2)  [right of=1, right=4mm] {b}; 
				\node[main] (3) [below of=1, below=4mm] {c}; 
				\node[main, \blockingcolor, dotted, thick] (4) [right of=3, right=4mm] {d};
				\node[main] (5) [right of=4, right=4mm] {e}; 
				
				\draw[\matchingcolor, \thickedge] (1) -- (3) node[near start, fill=white, scale=0.6] {3} 
				node[near end, fill=white, scale=0.6] {1};
				\draw[\zerocolor] (1) -- (2) node[near start, fill=white, scale=0.6] {1} 
				node[near end, fill=white, scale=0.6] {3};
				\draw[\matchingcolor, \thickedge] (2) -- (4) node[near start, fill=white, scale=0.6] {2} 
				node[near end, fill=white, scale=0.6] {3};
				\draw[\blockingcolor, dotted, \thickedge] (1) -- (4) node[near start, fill=white, scale=0.6] {2} 
				node[near end, fill=white, scale=0.6] {1};
				\draw[\zerocolor] (3) -- (4) node[near start, fill=white, scale=0.6] {2} 
				node[near end, fill=white, scale=0.6] {2};
				\draw[\blockingcolor, dotted, \thickedge] (2) -- (5) node[near start, fill=white, scale=0.6] {1} 
				node[near end, fill=white, scale=0.6] {1};
			\end{tikzpicture} 	
		\end{subfigure}
		\begin{subfigure}[b]{.50\textwidth}
			\begin{tikzpicture}[scale=1.5, transform shape,  main/.style = {draw, circle}]
				\node[main, \blockingcolor] (1) {a}; 
				\node[main, \blockingcolor] (2)  [right of=1, right=4mm] {b}; 
				\node[main] (3) [below of=1, below=4mm] {c}; 
				\node[main, \blockingcolor] (4) [right of=3, right=4mm] {d}; 
				\node[main] (5) [right of=4, right=4mm] {e}; 
				
				\draw[\matchingcolor, \thickedge,] (1) -- (3) node[near start, fill=white, scale=0.6] {3} 
				node[near end, fill=white, scale=0.6] {1};
				\draw[\zerocolor, {Circle[scale=1.4]}-] (1) -- (2) node[near start, fill=white, scale=0.6] {1} 
				node[near end, fill=white, scale=0.6] {3};
				\draw[\matchingcolor, \thickedge,] (2) -- (4) node[near start, fill=white, scale=0.6] {2} 
				node[near end, fill=white, scale=0.6] {3};
				\draw[\blockingcolor, {Circle[scale=0.7]}-{Circle[scale=0.7]}, dotted, \thickedge] (1) -- (4) node[near start, fill=white, scale=0.6] {2} 
				node[near end, fill=white, scale=0.6] {1};
				\draw[\zerocolor, -{Circle[scale=1.4]}] (3) -- (4) node[near start, fill=white, scale=0.6] {2} 
				node[near end, fill=white, scale=0.6] {2};
				\draw[\blockingcolor, {Circle[scale=0.7]}-, dotted, \thickedge] (2) -- (5) node[near start, fill=white, scale=0.6] {1} 
				node[near end, fill=white, scale=0.6] {1};
			\end{tikzpicture} 	
		\end{subfigure}
		\caption{An example of Inverse Popular Matching Problem. On the edges, the number indicates the preference (see the description of Fig. 1). On the left, the path $\langle a, d, b, e \rangle$ is a blocking structure that is eliminated by any non-empty subset of $\{a, d, b\}$. 
			The blocking nodes and edges are colored in \blockingcolor, while the matching edges are \matchingcolor.  
			On the right, if a circle on an edge is near an endpoint, it indicates that the edge is linked to that node.
		}
		\label{fig:examplenotions}
	\end{figure}

	\begin{defn}
		A node $v$ is considered a \textbf{blocking node} if it is a matched node and there is a blocking edge connected to it. (See an example in Figure \ref{fig:examplenotions}.)
	\end{defn}
	For a set of nodes $N$, let $G^N_M$ denote the graph obtained from $G$ by changing the preference list at every node in $N$ according to Observation \ref{obs:changing_a_preference_list_means} and deleting the obtained negative edges. 
	
	\begin{defn}
		A set $N$ eliminates a blocking edge $uv$ if it is not blocking in $G^N_M$. A zero edge or a blocking structure is eliminated by a set $N$ if it is not part of $G^N_M$. (An edge or a blocking structure is eliminated by a node $v$ if it is eliminated by $\{v\}$.)
	\end{defn}
	
	Let us note that a complete ordering of preferences is not essential for our results. For each node, it is sufficient to know, for every incident non-matching edge, whether that edge is more preferred over or less preferred than its matching edge. The following definition formalizes this information.
	We refer to an edge $uv$ in $G_M$ as \textbf{linked} to $v$ if $M(v)\neq \emptyset$ and $M(v)<_{v}u$. Every edge is linked to its endpoint(s) that can eliminate it. Note that a blocking edge connected to an unmatched node is only linked to the matched endpoint. (See an example in Figure \ref{fig:examplenotions}.)

	\subsection{NP-hardness of the Inverse Popular Matching Problem} \label{sec:non-bipartite}
	In this section, we consider a stronger version of  Problem \ref{prob:inverse_roommates}, where the matching is a perfect matching and the cost function is uniform. We demonstrate the NP-hardness of this problem. In other words, the following theorem will be proven.
	
	\begin{thm}\label{thm:non-bipartite_np_hard}
		The Inverse Popular Matching problem is NP-hard even if the input matching is a perfect matching and $c\equiv 1$. 
	\end{thm} 
	
	\begin{proof}
		
		We will establish the theorem from the NP-hardness of the minimum size vertex cover problem \cite{vertexcover}. 
		Let $G=(V,E)$ be an undirected graph. A subset of nodes $C\subseteq V$ is a vertex cover if every edge has at least one endpoint in $C$.
		\begin{prob}[\textbf{Minimum Vertex Cover problem}]\label{prob:minvertexcover}
			Input: an undirected graph $G=(V,E)$.\\
			Find a vertex cover $C$ that minimizes
			\begin{equation*}
				|C|.
			\end{equation*}
		\end{prob}	
		%
		Let $G=(V,E)$ be an instance of the Minimum Vertex Cover problem. In order to reduce it to the inverse popular matching problem, we create an auxiliary graph $G^*=(V^*, E^*)$ from $G$ as follows. (See Fig.~\ref{fig:non-bipartite}.)
		
		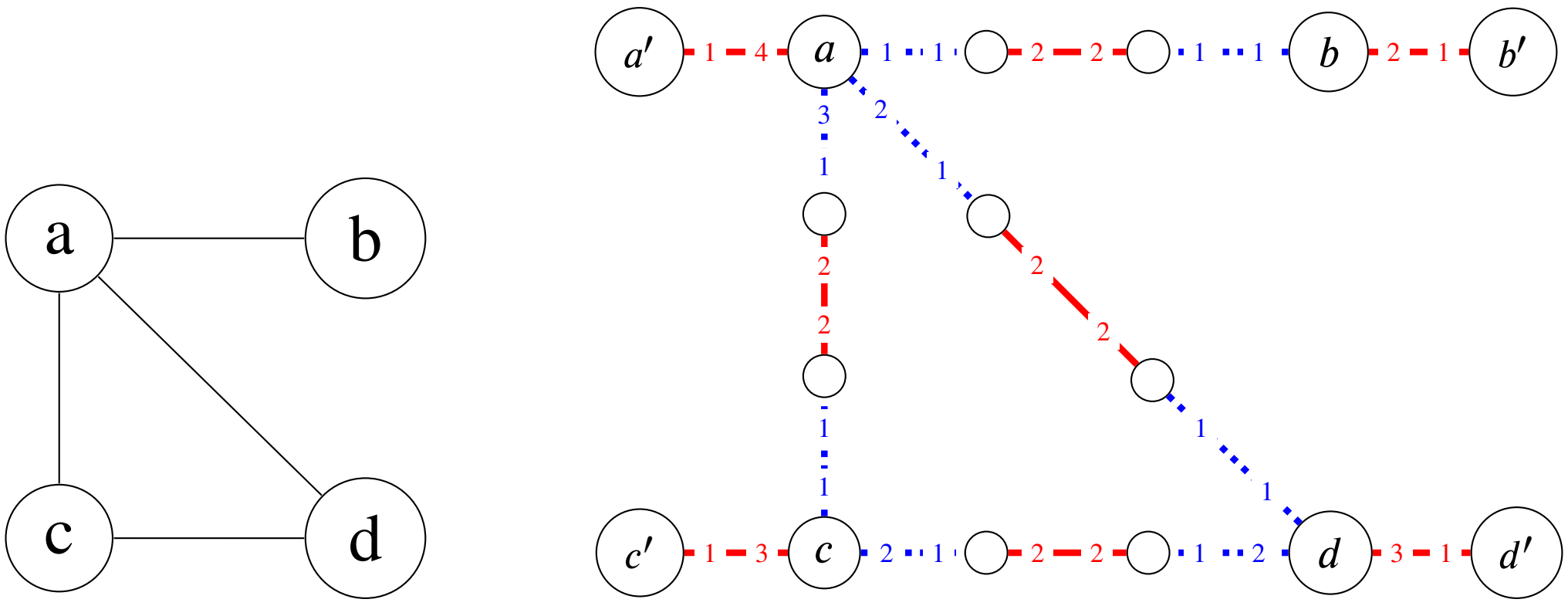
\begin{figure}
			\begin{subfigure}[b]{0.40\textwidth}
				\centering
				\begin{tikzpicture}[scale=1.5, transform shape,  main/.style = {draw, circle}]
					\node[main] (1) {a}; 
					\node[main] (2)  [right of=1, right=4mm] {b}; 
					\node[main] (3) [below of=1, below=4mm] {c}; 
					\node[main] (4) [right of=3, right=4mm] {d}; 
					
					\draw (1) -- (2);
					\draw (1) -- (3);
					\draw (1) -- (4);
					\draw (3) -- (4);
				\end{tikzpicture} 	
			\end{subfigure}
			\begin{subfigure}[b]{.60\textwidth}
				\begin{tikzpicture}[scale=1, transform shape,  main/.style = {draw, circle}]
					\node[main] (a) {$a$}; 
					\node[main] (Ab) [right of=a, right=2 mm] {};
					\node[main] (aB) [right of=Ab, right=2 mm] {};
					\node[main] (b)  [right of=aB, right=2mm] {$b$}; 
					\node[main] (Ac) [below of=a, below=2 mm] {};
					\node[main] (aC) [below of=Ac, below=2 mm] {};
					\node[main] (c) [below of=aC, below=2mm] {$c$};
					\node[main] (Cd) [right of=c, right=2 mm] {};
					\node[main] (cD) [right of=Cd, right=2 mm] {}; 
					\node[main] (d) [right of=cD, right=2mm] {$d$};
					\node[main] (Ad) [below right of=a, below right=8mm] {};
					\node[main] (aD) [below right of=Ad, below right=8mm] {}; 
					\node[main] (a')[left of=a, left=2mm] {\small$a'$}; 
					\node[main] (b')  [right of=b, right=2mm] {\small$b'$}; 
					\node[main] (c') [left of=c, left=2mm] {\small$c'$}; 
					\node[main] (d') [right of=d, right=2mm] {\small$d'$};
					
					\draw[\matchingcolor, \thickedge] (a) -- (a') 
					node[near start, fill=white, scale=0.6] {4} 
					node[near end, fill=white, scale=0.6] {1};
					\draw[\matchingcolor, \thickedge] (b) -- (b') 
					node[near start, fill=white, scale=0.6] {2} 
					node[near end, fill=white, scale=0.6] {1};
					\draw[\matchingcolor, \thickedge] (c) -- (c') 
					node[near start, fill=white, scale=0.6] {3} 
					node[near end, fill=white, scale=0.6] {1};
					\draw[\matchingcolor, \thickedge] (d) -- (d') 
					node[near start, fill=white, scale=0.6] {3} 
					node[near end, fill=white, scale=0.6] {1};
					\draw[\matchingcolor, \thickedge] (Ab) -- (aB) 
					node[near start, fill=white, scale=0.6] {2} 
					node[near end, fill=white, scale=0.6] {2};
					\draw[\matchingcolor, \thickedge] (Ac) -- (aC) 
					node[near start, fill=white, scale=0.6] {2} 
					node[near end, fill=white, scale=0.6] {2};
					\draw[\matchingcolor, \thickedge] (Ad) -- (aD) 
					node[near start, fill=white, scale=0.6] {2} 
					node[near end, fill=white, scale=0.6] {2};
					\draw[\matchingcolor, \thickedge] (Cd) -- (cD) 
					node[near start, fill=white, scale=0.6] {2} 
					node[near end, fill=white, scale=0.6] {2};
					\draw[\blockingcolor, dotted, \thickedge] (a) -- (Ab) 
					node[near start, fill=white, scale=0.6] {1} 
					node[near end, fill=white, scale=0.6] {1};
					\draw[\blockingcolor, dotted, \thickedge] (a) -- (Ad) 
					node[near start, fill=white, scale=0.6] {2} 
					node[near end, fill=white, scale=0.6] {1};
					\draw[\blockingcolor, dotted, \thickedge] (a) -- (Ac) 
					node[near start, fill=white, scale=0.6] {3} 
					node[near end, fill=white, scale=0.6] {1};
					\draw[\blockingcolor, dotted, \thickedge] (b) -- (aB) 
					node[near start, fill=white, scale=0.6] {1} 
					node[near end, fill=white, scale=0.6] {1};
					\draw[\blockingcolor, dotted, \thickedge] (c) -- (aC) 
					node[near start, fill=white, scale=0.6] {1} 
					node[near end, fill=white, scale=0.6] {1};
					\draw[\blockingcolor, dotted, \thickedge] (c) -- (Cd) 
					node[near start, fill=white, scale=0.6] {2} 
					node[near end, fill=white, scale=0.6] {1};
					\draw[\blockingcolor, dotted, \thickedge] (d) -- (aD) 
					node[near start, fill=white, scale=0.6] {1} 
					node[near end, fill=white, scale=0.6] {1};
					\draw[\blockingcolor, dotted, \thickedge] (d) -- (cD) 
					node[near start, fill=white, scale=0.6] {2} 
					node[near end, fill=white, scale=0.6] {1};
				\end{tikzpicture}
			\end{subfigure}
			\caption{An example of the Minimum Vertex Cover problem and its corresponding instance of Problem \ref{prob:inverse_roommates}. The matching edges are \matchingcolor. On the edges, the number indicates the preference (see the description of Fig. 1).}
			\label{fig:non-bipartite}
		\end{figure}	
		
		Let us start with a copy of $G$.
		We add a new node $v'$ for each node $v\in V$ and connect it with a matching edge $vv'$. Then, we subdivide every original edge $uv$ using two new points $w_{uv}$ and $w'_{uv}$, where $w_{uv} w'_{uv}$ is a matching edge for each $uv\in E$.
		Let us now define the preference lists. For every node, the matching edge is the least preferred edge, and the non-matching edges can be arranged in any order. The cost function $c(u)$ is equal to $1$ for any node $u\in V^*$. In conclusion, we obtain the following instance of Problem \ref{prob:inverse_roommates} with a perfect matching.
		\begin{align*}
			V^* &= \left\{v, v' \mid v\in V \right\}\cup \left\{w_{uv}, w'_{uv} \mid uv\in E \right\} \\
			E^* &= \left\{vv' \mid v\in V\right\}\cup \left\{u w_{uv},w_{uv} w'_{uv}, w'_{uv}v \mid uv\in E\right\} \\
			M^* &= \left\{ vv' \mid v\in V\right\} \cup \left\{w_{uv} w'_{uv} \mid uv\in E\right\}
		\end{align*}
		
		It is clear that $M^*$ is a perfect matching in $G^*=(V^*, E^*)$ and all non-matching edge are blocking edges. The blocking structures are only blocking paths $\langle u, w_{uv}, w'_{uv}, v \rangle$ for any edge $uv\in E$. 
		
		\begin{claim}\label{clm:gen:np_hard_eliminative_within_V}
			There is a minimal eliminative set of nodes that is a subset of $V$. 
		\end{claim}
		\begin{claimproof}
			By the construction, every edge  $u w_{uv}$ or $w'_{uv}v$ is included in exactly one blocking structure, which is the blocking path $\langle u, w_{uv}, w'_{uv}, v \rangle$. Therefore, instead of modifying the preferences at $w_{uv}$ or at $w'_{uv}$, changing the preference list at $u$ or $v$ eliminates this path as well. By Observation \ref{obs:no_unmatched_and_matchingfavourite}, a minimal eliminative set with respect to containment does not contain $v'$ for any $v\in V$. Thus, there is a minimal eliminative set containing only original nodes. 
		\end{claimproof}

		\begin{claim}\label{lem:vertex_cover_equivalent_eliminative}
			There exists an eliminative set of nodes with cost $k$ in $G^*$ if and only if there is a vertex cover of size $k$ in $G$.
		\end{claim}
		
		\begin{claimproof}
			Let $F\subseteq V'$ be an eliminative set of nodes. Due to Claim \ref{clm:gen:np_hard_eliminative_within_V}, we can assume that $F\subseteq V$ holds. Let $uv\in E$ be an arbitrary edge in the original graph $G$. Since the blocking path $\langle u, w_{uv}, w'_{uv}, v \rangle$ is eliminated by $F$, either $u\in F$ or $v\in F$ holds. Thus, the set $F$ is a vertex cover in $G$. Similarly, it can be obtained that any vertex cover is an eliminative set of nodes in $(G^*, M^*, <,  \mathbbm{1})$.
		\end{claimproof}
		
		Changing the preference list at any node in $V$ does not cause any edge to become negative. Furthermore, this modification does not affect the type of edges that are not connected to the altered node. Consequently, any blocking path $\langle u, w_{uv}, w'_{uv}, v \rangle$ will remain a blocking path unless one of its nodes is modified.
		 
		Thus, solving Problem \ref{prob:inverse_roommates} in $G^*$ is equivalent to solving the minimum vertex cover problem in $G$. This finishes the proof of Theorem \ref{thm:non-bipartite_np_hard}.
	\end{proof} 
	
	\section{Inverse Bipartite Popular Matching Problem} \label{sec:bipartite_with_nonmax}
	
	In this section, we consider Problem \ref{prob:inverse_roommates} when the input graph is a bipartite graph $G=(S, T, E)$ and the cost function is uniform, and show that this problem is NP-hard. Namely, the following theorem will be proven. 
	
	\begin{thm}
		\label{thm:bipartite_NPhard}
		The Inverse Popular Matching problem (Problem \ref{prob:inverse_roommates}) is NP-hard even for a bipartite graph and $c\equiv 1$. 
	\end{thm}
	 	We will reduce from a special version of the $3$-SAT problem. In the $1$-in-$3$-SAT$+$ problem, a $3$-CNF formula without negated variables is given, and the aim is to decide whether there exists a satisfying assignment where exactly one variable is true in each clause. This problem is NP-complete \cite{1-in-3sat+}. 
		
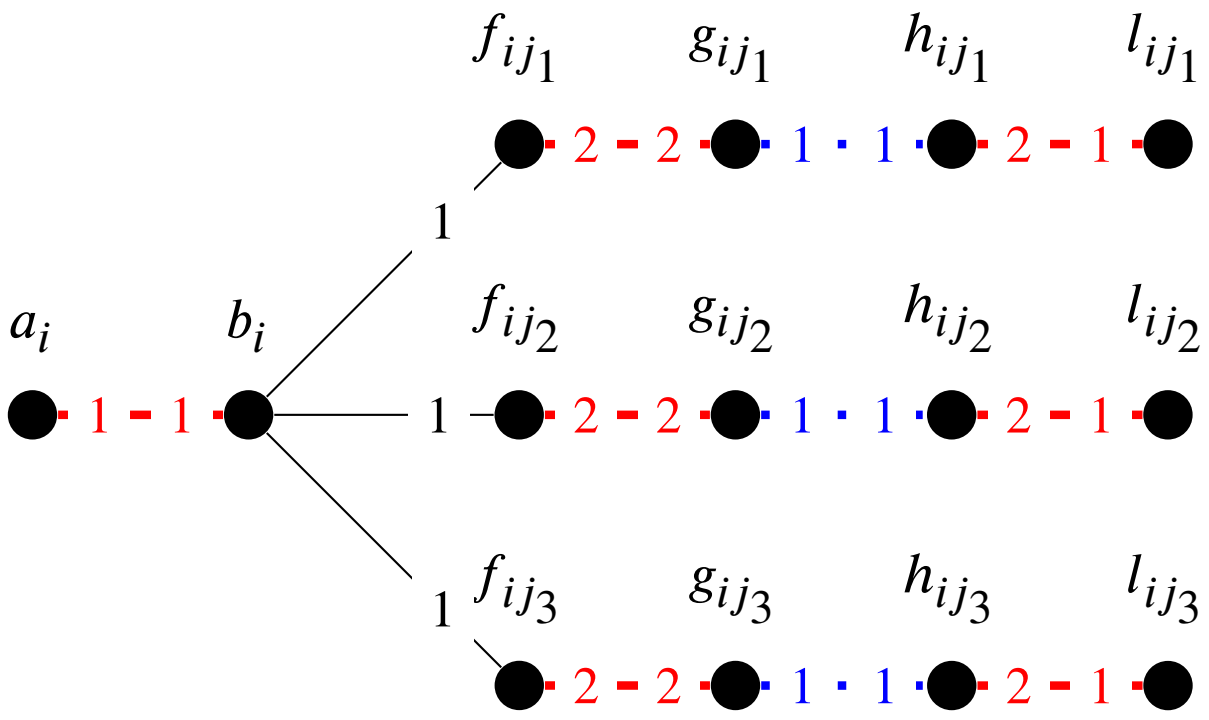
\begin{figure}[h]
			\centering
			\begin{tikzpicture}[scale=1.8, transform shape,  main/.style = {circle, fill, scale=0.5}]
				
				\node[main,  label={above:\tiny$a_{i}$}] 
				(a) [] {};
				\node[main,  label={above:\tiny$b_{i}$}] 
				(b) [right of=a, right=2mm] {};
				
				\node[main,  label={above:\tiny$f_{ij_2}$}]
				(f2) [right of=b, right=4mm] {};
				\node[main,  label={above:\tiny$g_{ij_2}$}] 
				(g2) [right of=f2, right=2mm] {};
				\node[main,  label={above:\tiny$h_{ij_2}$}] 
				(h2) [right of=g2, right=2mm] {};
				\node[main,  label={above:\tiny$l_{ij_2}$}] 
				(l2) [right of=h2, right=2mm] {};
				
				\node[main,  label={above:\tiny$f_{ij_1}$}] 
				(f1) [above of=f2, above=4mm] {};
				\node[main,  label={above:\tiny$g_{ij_1}$}] 
				(g1) [right of=f1, right=2mm] {};
				\node[main,  label={above:\tiny$h_{ij_1}$}] 	
				(h1) [right of=g1, right=2mm] {};
				\node[main,  label={above:\tiny$l_{ij_1}$}] 
				(l1) [right of=h1, right=2mm] {}; 
				
				\node[main,  label={above:\tiny$f_{ij_3}$}] 
				(f3) [below of=f2, below=4mm] {};
				\node[main,  label={above:\tiny$g_{ij_3}$}] 
				(g3) [right of=f3, right=2mm] {};
				\node[main,  label={above:\tiny$h_{ij_3}$}] 	
				(h3) [right of=g3, right=2mm] {};
				\node[main,  label={above:\tiny$l_{ij_3}$}] 
				(l3) [right of=h3, right=2mm] {};
				
				\draw[\matchingcolor, \thickedge] (a) -- (b)  
				node[near start, fill=white, scale=0.5] {1}
				node[near end, fill=white, scale=0.5] {1};
				
				\draw[\zerocolor] (b) -- (f1)  
				node[near end, fill=white, scale=0.5] {1};
				\draw[\zerocolor] (b) -- (f2)  
				node[near end, fill=white, scale=0.5] {1};
				\draw[\zerocolor] (b) -- (f3)  
				node[near end, fill=white, scale=0.5] {1};
				
				\draw[\matchingcolor, \thickedge] (f1) -- (g1)  
				node[near start, fill=white, scale=0.5] {2}
				node[near end, fill=white, scale=0.5] {2};
				\draw[\blockingcolor, dotted, \thickedge] (g1) -- (h1)  
				node[near start, fill=white, scale=0.5] {1}
				node[near end, fill=white, scale=0.5] {1};
				\draw[\matchingcolor, \thickedge] (h1) -- (l1)  
				node[near start, fill=white, scale=0.5] {2}
				node[near end, fill=white, scale=0.5] {1};
				\draw[\matchingcolor, \thickedge] (f2) -- (g2)  
				node[near start, fill=white, scale=0.5] {2}
				node[near end, fill=white, scale=0.5] {2};
				\draw[\blockingcolor, dotted, \thickedge] (g2) -- (h2)  
				node[near start, fill=white, scale=0.5] {1}
				node[near end, fill=white, scale=0.5] {1};
				\draw[\matchingcolor, \thickedge] (h2) -- (l2)  
				node[near start, fill=white, scale=0.5] {2}
				node[near end, fill=white, scale=0.5] {1};
				\draw[\matchingcolor, \thickedge] (f3) -- (g3)  
				node[near start, fill=white, scale=0.5] {2}
				node[near end, fill=white, scale=0.5] {2};
				\draw[\blockingcolor, dotted, \thickedge] (g3) -- (h3)  
				node[near start, fill=white, scale=0.5] {1}
				node[near end, fill=white, scale=0.5] {1};
				\draw[\matchingcolor, \thickedge] (h3) -- (l3)  
				node[near start, fill=white, scale=0.5] {2}
				node[near end, fill=white, scale=0.5] {1};
			\end{tikzpicture}
			\caption{Subgraph of $G$, where $cl(i)=\{j_1, j_2, j_3\}$. The matching edges are \matchingcolor, while the zero edges are \zerocolor.  On the edges, the number indicates the preference (see the description of Fig. 1).}
			\label{fig:bottom_part_of_G}
		\end{figure}

		Let $\Phi$ be an instance of the $1$-in-$3$-SAT$+$ problem. Let us denote the variables of $\Phi$ by $X_1, X_2, \dots X_n$ and the clauses by $C_1, C_2, \dots C_k$, where $C_j=(X_{i_1}\lor X_{i_2} \lor X_{i_3})$. Let $cl(i)$ be the set of indices of the clauses that contain $X_i$.
		The proof of Theorem \ref{thm:bipartite_NPhard} will result from Lemma \ref{lem:4k_eliminative_ifandonlyif_satisfied}. To state this lemma, we first create an auxiliary graph $G$ in the following manner. 
		For every $i\in \{1,2,\dots n\}$, two nodes $a_i$, $b_i$ and a matching edge $a_i b_i$ are added to  
		$G$. 
		This matching edge $a_ib_i$ will be the most preferred one for both $a_i$ and $b_i$. The following nodes and edges are added to $G$ for every $j\in cl(i)$.  (See Fig. \ref{fig:bottom_part_of_G}.)
		\begin{itemize}
			\item A path $\langle f_{ij}, g_{ij}, h_{ij}, l_{ij}\rangle$, where the first edge and the last edge are matching edges. The matching edge will be the least favourite one for all of $f_{ij}, g_{ij}, h_{ij}$ and $l_{ij}$.
			\item Edge $b_i f_{ij}$ that is linked to $f_{ij}$. (As we defined before, the matching edge is the most preferred one for $b_i$, and it is the least favourite one for $f_{ij}$.)
		\end{itemize}
		
\begin{figure}
			\centering
			\begin{tikzpicture}[scale=2, transform shape,  main/.style = {circle, fill, scale=0.5}]
				\node[main, label={above:\tiny$o_{j}$}] 
				(o) {}; 
				\node[main, label={below:\tiny$p_{j}$}] 
				(p) [below of=o, below=2mm] {}; 
				\node[main, label={above:\tiny$q_{j}$}] 
				(q) [right of=o, right=2mm] {}; 
				\node[main, label={below:\tiny$r_j$}]  
				(r) [below of=q, below=2mm] {}; 
				
				\node[main, label={above right:\tiny$u_{i_{1}j}$}] 
				(u1) [right of=q, right=2mm] {}; 
				\node[main,  label={below right:\tiny$t_{i_1j}$}]
				(t1) [below of=u1, below=2mm] {}; 
				\node[main,  label={below:\tiny$a_{i_1}$}]
				(a1) [below of=t1, below=2mm] {}; 
				\node[main, black!50!green, label={above:\tiny$v_{i_1j}$}]  
				(v1) [above of=u1, above=2mm] {}; 
				\node[main, label={above right:\tiny$u_{i_2j}$}] 
				(u2) [right of=u1, right=2mm] {}; 
				\node[main,  label={below right:\tiny$t_{i_2j}$}]
				(t2) [below of=u2, below=2mm] {};
				\node[main,  label={below:\tiny$a_{i_2}$}]
				(a2) [below of=t2, below=2mm] {}; 
				\node[main, black!50!green, label={above:\tiny$v_{i_2j}$}]  
				(v2) [above of=u2, above=2mm] {}; 
				\node[main] 
				(u3) [right of=u2, right=2mm] {}; 
				\node[main,  label={below right:\tiny$t_{i_3j}$}]
				(t3) [below of=u3, below=2mm] {}; 
				\node[main,  label={below:\tiny$a_{i_3}$}]
				(a3) [below of=t3, below=2mm] {}; 
				\node[main, black!50!green, label={above:\tiny$v_{i_3j}$}]  
				(v3) [above of=u3, above=2mm] {}; 
				
				\node[main, label={above:\tiny$x_{j}$}] 
				(x) [right of=u3, right=2mm] {}; 
				\node[main, label={below:\tiny$y_{j}$}] 
				(y) [below of=x, below=2mm] {}; 
				\node[main, black!50!green, label={above:\tiny$z_j$}] 
				(z) [right of=x, right=2mm] {};

				\draw[\zerocolor] (v1) -- (u1)  
				node[near start, fill=white, scale=0.5] {1}
				node[near end, fill=white, scale=0.5] {2};
				\draw[\matchingcolor, \thickedge] (u1) -- (t1)  
				node[near start, fill=white, scale=0.5] {1}
				node[near end, fill=white, scale=0.5] {3};
				\draw[\zerocolor] (t1) -- (a1)  
				node[near start, fill=white, scale=0.5] {1};
				\draw[\zerocolor] (v2) -- (u2)  
				node[near start, fill=white, scale=0.5] {1}
				node[near end, fill=white, scale=0.5] {2};
				\draw[\matchingcolor, \thickedge] (u2) -- (t2)  
				node[near start, fill=white, scale=0.5] {1}
				node[near end, fill=white, scale=0.5] {3};
				\draw[\zerocolor] (t2) -- (a2)  
				node[near start, fill=white, scale=0.5] {1};
				\draw[\zerocolor] (v3) -- (u3)  
				node[near start, fill=white, scale=0.5] {1}
				node[near end, fill=white, scale=0.5] {2};
				\draw[\matchingcolor, \thickedge] (u3) -- (t3)  
				node[near start, fill=white, scale=0.5] {1}
				node[near end, fill=white, scale=0.5] {3};
				\draw[\zerocolor] (t3) -- (a3)  
				node[near start, fill=white, scale=0.5] {1};
				\draw[\matchingcolor, \thickedge] (o) -- (p)  
				node[near start, fill=white, scale=0.5] {1}
				node[near end, fill=white, scale=0.5] {2};
				\draw[\matchingcolor, \thickedge] (q) -- (r)  
				node[near start, fill=white, scale=0.5] {2}
				node[near end, fill=white, scale=0.5] {2};
				\draw[\matchingcolor, \thickedge] (x) -- (y)  
				node[near start, fill=white, scale=0.5] {1}
				node[near end, fill=white, scale=0.5] {1};
				
				\draw[\blockingcolor, dotted, \thickedge] (p) -- (q)  
				node[near start, fill=white, scale=0.5] {1}
				node[near end, fill=white, scale=0.5] {1};
				\draw[\zerocolor] (r) -- (u1)  
				node[near start, fill=white, scale=0.5] {1}
				node[near end, fill=white, scale=0.5] {3};
				\draw[\zerocolor] (t1) -- (u2)  
				node[near start, fill=white, scale=0.5] {2}
				node[near end, fill=white, scale=0.5] {3};
				\draw[\zerocolor] (t2) -- (u3)  
				node[near start, fill=white, scale=0.5] {2}
				node[near end, fill=white, scale=0.5] {3};
				\draw[\zerocolor] (t3) -- (x)  
				node[near start, fill=white, scale=0.5] {2}
				node[near end, fill=white, scale=0.5] {2};
				\draw[\zerocolor] (y) -- (z)  
				node[near start, fill=white, scale=0.5] {2}
				node[near end, fill=white, scale=0.5] {1};
			\end{tikzpicture}
			\caption{A part of $G$, where $C_j=(X_{i_1}\lor X_{i_2} \lor X_{i_3})$. The matching edges are \matchingcolor, while the zero edges are \zerocolor, and the blocking edges are \blockingcolor. The unmatched nodes are green.  On the edges, the number indicates the preference (see the description of Fig. 1).}
			\label{fig:subsubgraph_for_Cj_with_l}
		\end{figure}
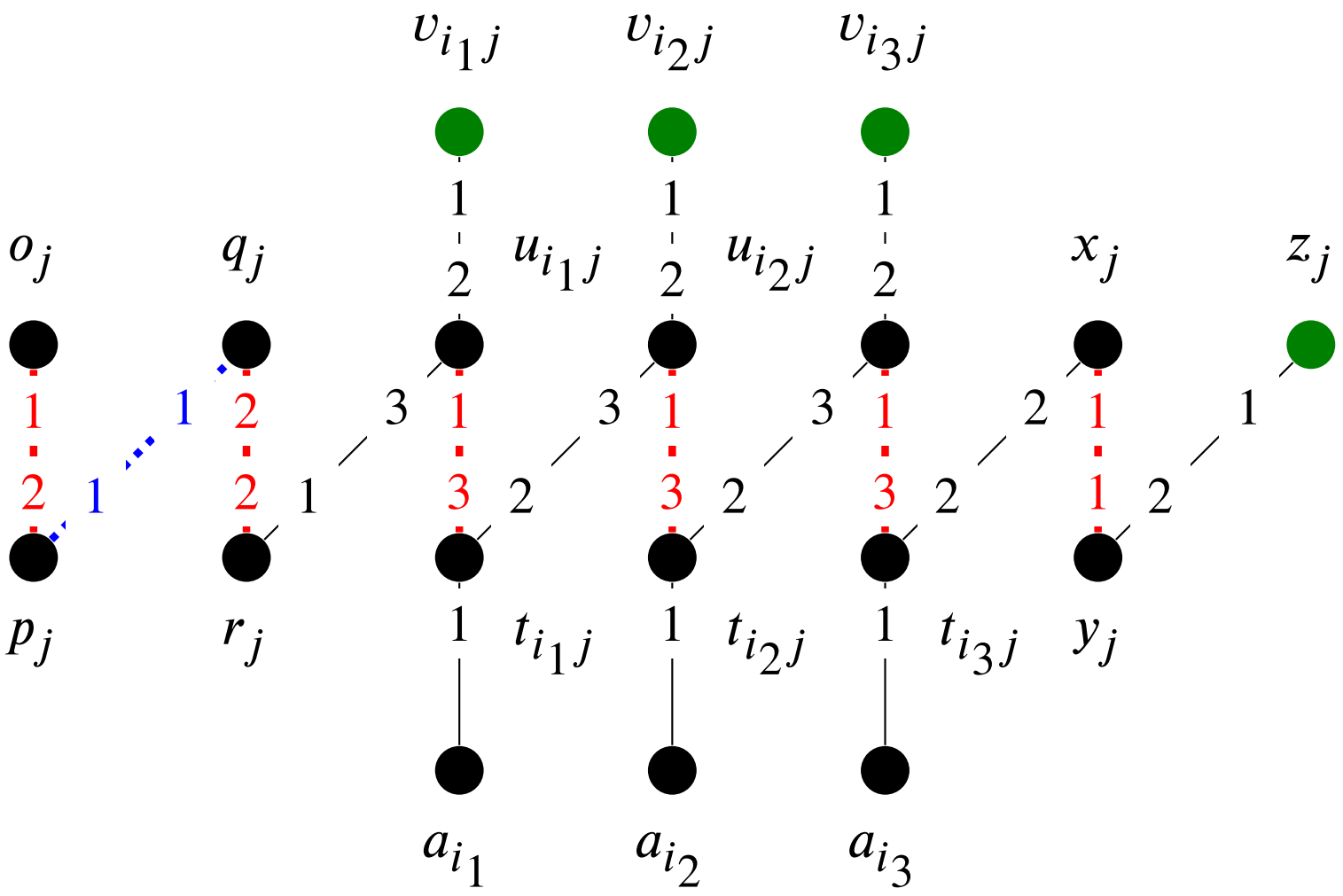

		Next, two identical subgraphs of $G$ are constructed by adding the following nodes and edges to $G$ for any clause $C_j=(X_{i_1}\lor X_{i_2} \lor X_{i_3})$. (See Fig \ref{fig:subsubgraph_for_Cj_with_l}.)
		
		\begin{itemize}
			\item Paths $\langle t_{i_kj}, u_{i_kj} ,v_{i_kj}\rangle$ and $\langle t'_{i_kj}, u'_{i_kj} ,v'_{i_kj}\rangle$ for any $k\in\{1,2,3\}$, where the first edges are matching edges, while $v_{i_kj}$ and $v'_{i_kj}$ are uncovered by $M$. 
			The matching edge will be the most preferred one for $u_{i_kj}$ or $u'_{i_kj}$, and it will be the least favourite one for $t_{i_kj}$ and $t'_{i_kj}$. 
			\item Edges $a_{i_k} t_{i_kj}$ and $a_{i_k} t'_{i_kj}$ that are linked to $t_{i_kj}$ and $t'_{i_kj}$ for any $k\in\{1,2,3\}$, respectively. (As we defined before, the matching edge is the most preferred one for $a_i$, and it is the least favourite one for $t_{ij}$ and $t'_{ij}$.)
			\item Edges $u_{i_{k}j} t_{i_{k-1}j}$ and  $u'_{i_{k}j} t'_{i_{k-1}j}$ for $k\in \{3,2\}$, that are linked to $t_{i_{k-1}j}$ and $t'_{i_{k-1}j}$, respectively. 
			\item Paths $\langle x_j, y_j, z_j\rangle$ and $\langle x'_j, y'_j, z'_j \rangle$, where the first edges are matching edges and the nodes $z_j$,  $z'_j$ are unmatched. The matching edges $x_jy_j$ and $x'_jy'_j$ will be the most preferred one for all of $x_j, y_j, x'_j, y'_j$. 
			\item Edges $x_{j} t_{i_{3}j}$ and  $x'_{j} t'_{i_{3}j}$, linked to $t_{i_{3}j}$ and $t'_{i_{3}j}$, respectively.
			\item  Paths $\langle o_j, p_j, q_j, r_j\rangle$ and $\langle o'_j, p'_j, q'_j, r'_j\rangle$, where the first edges and last edges are matching edges. Matching edges $o_jp_j$, $o'_j p'_j$ and $q_j r_j$, $q'_j r'_j$ will be the least preferred ones for all of their nodes.  
			\item Edges $u_{i_{1}j} r_{j}$ and  $u'_{i_{1}j} r'_{j}$, that are linked to $r_{j}$ and $r'_{j}$, respectively. 
		\end{itemize}

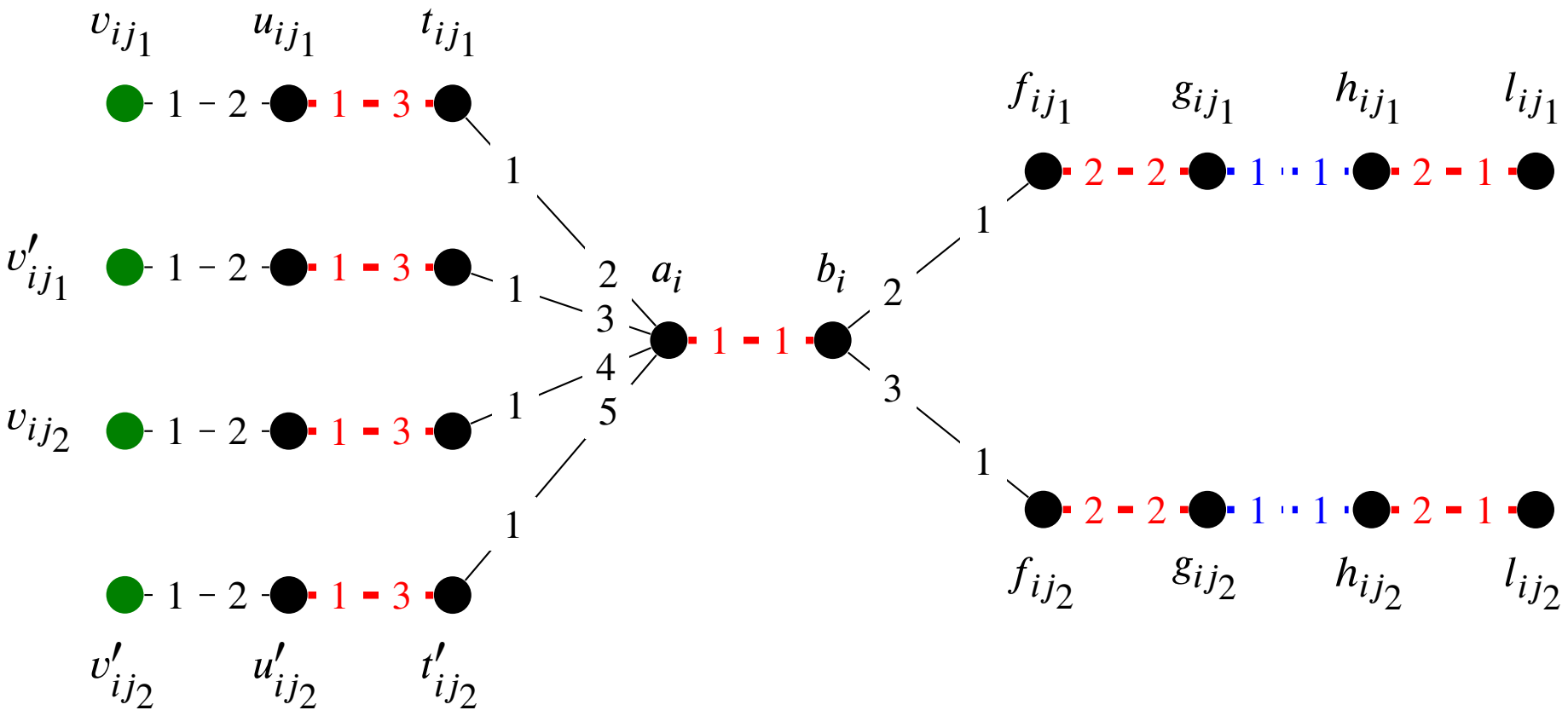
\begin{figure}
			\centering
			\begin{tikzpicture}[scale=1.6, transform shape,  main/.style = {circle, fill, scale=0.5}]
				\node[main, black!50!green, label={above:\tiny$v_{ij_1}$}] 
				(v1) {}; 
				\node[main, label={above:\tiny$u_{ij_1}$}] 
				(u1) [right of=v1, right=2mm] {}; 
				\node[main,  label={above:\tiny$t_{ij_1}$}] 
				(t1) [right of=u1, right=2mm] {}; 
				\node[main, black!50!green, label={left:\tiny$v'_{ij_1}$}]  
				(v'1) [below of=v1, below=2mm] {}; 
				\node[main] (u'1) [right of=v'1, right=2mm] {}; 
				\node[main] (t'1) [right of=u'1, right=2mm] {}; 
				\node[main, black!50!green, label={left:\tiny$v_{ij_2}$}]  
				(v2) [below of=v'1, below=2mm] {}; 
				\node[main] (u2) [right of=v2, right=2mm] {}; 
				\node[main] (t2) [right of=u2, right=2mm] {};
				\node[main, black!50!green, label={below:\tiny$v'_{ij_2}$}] 
				(v'2) [below of=v2, below=2mm] {}; 
				\node[main, label={below:\tiny$u'_{ij_2}$}] 
				(u'2) [right of=v'2, right=2mm] {}; 
				\node[main,  label={below:\tiny$t'_{ij_2}$}] 
				(t'2) [right of=u'2, right=2mm] {};
				\node[main,  label={above:\tiny$a_i$}] 
				(a) [below right of=t'1, right=6mm] {};
				\node[main,  label={above:\tiny$b_i$}] 
				(b) [right of=a, right=2mm] {};
				\node[main,  label={above:\tiny$f_{ij_1}$}] 
				(f1) [above right of=b, above right=4mm and 6mm] {};
				\node[main,  label={above:\tiny$g_{ij_1}$}] 
				(g1) [right of=f1, right=2mm] {};
				\node[main,  label={above:\tiny$h_{ij_1}$}] 	
				(h1) [right of=g1, right=2mm] {};
				\node[main,  label={above:\tiny$l_{ij_1}$}] 
				(l1) [right of=h1, right=2mm] {};
				\node[main,  label={below:\tiny$f_{ij_2}$}] 
				(f2) [below right of=b, below right=4mm and 6mm] {};
				\node[main, label={below:\tiny$g_{ij_2}$}] 
				(g2) [right of=f2, right=2mm] {};
				\node[main, label={below:\tiny$h_{ij_2}$}] 
				(h2) [right of=g2, right=2mm] {};
				\node[main,  label={below:\tiny$l_{ij_2}$}] 
				(l2) [right of=h2, right=2mm] {};

				\draw[\zerocolor] (v1) -- (u1)  
				node[near start, fill=white, scale=0.5] {1}
				node[near end, fill=white, scale=0.5] {2};
				\draw[\matchingcolor, \thickedge] (u1) -- (t1)  
				node[near start, fill=white, scale=0.5] {1}
				node[near end, fill=white, scale=0.5] {3};
				\draw[\zerocolor] (v'1) -- (u'1)  
				node[near start, fill=white, scale=0.5] {1}
				node[near end, fill=white, scale=0.5] {2};
				\draw[\matchingcolor, \thickedge] (u'1) -- (t'1)  
				node[near start, fill=white, scale=0.5] {1}
				node[near end, fill=white, scale=0.5] {3};
				\draw[\zerocolor] (v2) -- (u2)  
				node[near start, fill=white, scale=0.5] {1}
				node[near end, fill=white, scale=0.5] {2};
				\draw[\matchingcolor, \thickedge] (u2) -- (t2)  
				node[near start, fill=white, scale=0.5] {1}
				node[near end, fill=white, scale=0.5] {3};
				\draw[\zerocolor] (v'2) -- (u'2)  
				node[near start, fill=white, scale=0.5] {1}
				node[near end, fill=white, scale=0.5] {2};
				\draw[\matchingcolor, \thickedge] (u'2) -- (t'2)  
				node[near start, fill=white, scale=0.5] {1}
				node[near end, fill=white, scale=0.5] {3};
				
				\draw[\zerocolor] (t1) -- (a)  
				node[near start, fill=white, scale=0.5] {1}
				node[near end, fill=white, scale=0.5] {2};
				\draw[\zerocolor] (t'1) -- (a)  
				node[near start, fill=white, scale=0.5] {1}
				node[near end, fill=white, scale=0.5] {3};
				\draw[\zerocolor] (t2) -- (a)  
				node[near start, fill=white, scale=0.5] {1}
				node[near end, fill=white, scale=0.5] {4};
				\draw[\zerocolor] (t'2) -- (a)  
				node[near start, fill=white, scale=0.5] {1}
				node[near end, fill=white, scale=0.5] {5};
				
				\draw[\matchingcolor, \thickedge] (a) -- (b)  
				node[near start, fill=white, scale=0.5] {1}
				node[near end, fill=white, scale=0.5] {1};
				
				\draw[\zerocolor] (b) -- (f1)  
				node[near start, fill=white, scale=0.5] {2}
				node[near end, fill=white, scale=0.5] {1};
				\draw[\zerocolor] (b) -- (f2)  
				node[near start, fill=white, scale=0.5] {3}
				node[near end, fill=white, scale=0.5] {1};
				
				\draw[\matchingcolor, \thickedge] (f1) -- (g1)  
				node[near start, fill=white, scale=0.5] {2}
				node[near end, fill=white, scale=0.5] {2};
				\draw[\blockingcolor, dotted, \thickedge] (g1) -- (h1)  
				node[near start, fill=white, scale=0.5] {1}
				node[near end, fill=white, scale=0.5] {1};
				\draw[\matchingcolor, \thickedge] (h1) -- (l1)  
				node[near start, fill=white, scale=0.5] {2}
				node[near end, fill=white, scale=0.5] {1};
				\draw[\matchingcolor, \thickedge] (f2) -- (g2)  
				node[near start, fill=white, scale=0.5] {2}
				node[near end, fill=white, scale=0.5] {2};
				\draw[\blockingcolor, dotted, \thickedge] (g2) -- (h2)  
				node[near start, fill=white, scale=0.5] {1}
				node[near end, fill=white, scale=0.5] {1};
				\draw[\matchingcolor, \thickedge] (h2) -- (l2)  
				node[near start, fill=white, scale=0.5] {2}
				node[near end, fill=white, scale=0.5] {1};
			\end{tikzpicture}
			\caption{The subgraph $G_{X_i}$, where $cl(i)=\{j_1, j_2\}$. The matching edges are \matchingcolor, while the zero edges are \zerocolor, and the blocking edges are \blockingcolor. The unmatched nodes are green. On the edges, the number indicates the preference (see the description of Fig. 1).}
			\label{fig:subgraph_for_Xi}
		\end{figure}

		This finishes the building of the auxiliary graph $G$.
		Let us consider the subgraph induced by the following nodes for any $i\in\{1,2\dots n\}$. 
		\begin{equation*}
			\left\{t_{ij}, t'_{ij}, u_{ij}, u'_{ij} v_{ij}, v'_{ij}, f_{ij}, g_{ij}, h_{ij}, l_{ij} \mid j\in cl(i) \right\}
			\cup \left\{a_{i}, b_{i}\right\}
		\end{equation*}
		This subgraph is called as being associated with the variable $X_i$ and denoted by $G_{X_i}$. (See Fig. \ref{fig:subgraph_for_Xi}.)
		
		We will define another subgraph within $G$ that is related to a clause $C_j$ and denote this subgraph by $G_{C_j}$. 
		For a clause $C_j=(X_{i_1}\lor X_{i_2} \lor X_{i_3})$, the subgraph $G_{C_j}$ contains the following nodes and the existing edges between them. 
		(See Fig. \ref{fig:subgraph_for_Cj}.)
		\begin{equation*}
			\begin{split}
				\left\{t_{i_kj}, t'_{i_kj}, u_{i_kj}, u'_{i_kj} v_{i_kj}, v'_{i_kj}, a_{i_k}, b_{i_k}, f_{i_kj}, g_{i_kj}, h_{i_kj}, l_{i_kj} \mid k\in\{1,2,3\} \right\} \cup \\
				\left\{o_{j}, o'_{j}, p_{j}, p'_{j}, q_{j}, q'_{j}, r_j, r'_j, x_{j}, x'_{j}, y_{j}, y'_{j} z_{j}, z'_{j} \right\} 
			\end{split}
		\end{equation*}

		As a result of the construction, the blocking edges of $G$ are the followings.  
		\begin{equation}\label{eq:blocking_edges}
			\left\{g_{ij}h_{ij} \mid  j\in \{1,2,\dots k, X_i\in C_j \right\} \cup \left\{ p_{j}q_{j}, p'_{j}q'_{j} \mid j\in \{1,2,\dots k\}\right\}
		\end{equation}
		
		Finally, the unmatched nodes of $G$ are the following ones. 
		\begin{equation}
			\left\{v_{ij}, v'_{ij}, z_{j}, \mid X_i\in C_j \right\}
		\end{equation}
		
		\begin{figure}[h]
			\centering
			\begin{tikzpicture}[scale=1.5, transform shape,  main/.style = {circle, fill, scale=0.5}]
				\node[main, label={above:\tiny$o_{j}$}] 
				(o) {}; 
				\node[main, label={below:\tiny$p_{j}$}] 
				(p) [below of=o, below=2mm] {}; 
				\node[main, label={above:\tiny$q_{j}$}] 
				(q) [right of=o, right=2mm] {}; 
				\node[main, label={below:\tiny$r_j$}]  
				(r) [below of=q, below=2mm] {}; 
				
				\node[main, label={above right:\tiny$u_{i_1j}$}] 
				(u1) [right of=q, right=2mm] {}; 
				\node[main,  label={below:\tiny$t_{i_1j}$}]
				(t1) [below of=u1, below=2mm] {}; 
				\node[main, black!50!green, label={above:\tiny$v_{i_1j}$}]  
				(v1) [above of=u1, above=2mm] {}; 
				\node[main, label={above right:\tiny$u_{i_2j}$}] 
				(u2) [right of=u1, right=2mm] {}; 
				\node[main]
				(t2) [below of=u2, below=2mm] {}; 
				\node[main, black!50!green, label={above:\tiny$v_{i_2j}$}]  
				(v2) [above of=u2, above=2mm] {}; 
				\node[main] 
				(u3) [right of=u2, right=2mm] {}; 
				\node[main]
				(t3) [below of=u3, below=2mm] {}; 
				\node[main, black!50!green, label={above:\tiny$v_{i_3j}$}]  
				(v3) [above of=u3, above=2mm] {}; 
				
				\node[main, label={above:\tiny$x_{j}$}] 
				(x) [right of=u3, right=2mm] {}; 
				\node[main] 
				(y) [below of=x, below=2mm] {}; 
				\node[main, black!50!green,  label={above:\tiny$z_j$}] 
				(z) [right of=x, right=2mm] {}; 
				
				\node[main, label={above:\tiny$o'_{j}$}] 
				(o') [right of=z, right=4mm] {}; 
				\node[main, label={below:\tiny$p'_{j}$}] 
				(p') [below of=o', below=2mm] {}; 
				\node[main, label={above:\tiny$q'_{j}$}] 
				(q') [right of=o', right=2mm] {}; 
				\node[main]  
				(r') [below of=q', below=2mm] {}; 
				
				\node[main, label={above right:\tiny$u'_{i_1j}$}] 
				(u'1) [right of=q', right=2mm] {}; 
				\node[main]
				(t'1) [below of=u'1, below=2mm] {}; 
				\node[main, black!50!green, label={above:\tiny$v'_{i_1j}$}]  
				(v'1) [above of=u'1, above=2mm] {}; 
				\node[main, label={above right:\tiny$u'_{i_2j}$}] 
				(u'2) [right of=u'1, right=2mm] {}; 
				\node[main]
				(t'2) [below of=u'2, below=2mm] {}; 
				\node[main, black!50!green, label={above:\tiny$v'_{i_2j}$}]  
				(v'2) [above of=u'2, above=2mm] {}; 
				\node[main] 
				(u'3) [right of=u'2, right=2mm] {}; 
				\node[main,  label={below:\tiny$t'_{i_3j}$}]
				(t'3) [below of=u'3, below=2mm] {}; 
				\node[main, black!50!green,  label={above:\tiny$v_{i_3j}$}]  
				(v'3) [above of=u'3, above=2mm] {}; 
				
				\node[main, label={above:\tiny$x'_{j}$}] 
				(x') [right of=u'3, right=2mm] {}; 
				\node[main, label={below:\tiny$y'_{j}$}] 
				(y') [below of=x', below=2mm] {}; 
				\node[main, black!50!green, label={above:\tiny$z'_j$}] 
				(z') [right of=x', right=2mm] {}; 
				
				\node[main,  label={left:\tiny$a_{i_1}$}] 
				(a1) [below of=t3, below=10mm] {};
				\node[main,  label={left:\tiny$b_{i_1}$}] 
				(b1) [below of=a1, below=2mm] {};
				\node[main,  label={left:\tiny$a_{i_2}$}] 
				(a2) [right of=a1, right=10mm] {};
				\node[main,  label={left:\tiny$b_{i_2}$}] 
				(b2) [below of=a2, below=2mm] {};
				\node[main,  label={right:\tiny$a_{i_3}$}] 
				(a3) [right of=a2, right=10mm] {};
				\node[main,  label={right:\tiny$b_{i_3}$}] 
				(b3) [below of=a3, below=2mm] {};
				
				\node[main,  label={right:\tiny$f_{i_1j}$}] 
				(f1) [below of=b1, below=4mm] {};
				\node[main,  label={right:\tiny$g_{i_1j}$}] 
				(g1) [below of=f1, below=2mm] {};
				\node[main,  label={right:\tiny$h_{i_1j}$}] 	
				(h1) [below of=g1, below=2mm] {};
				\node[main,  label={right:\tiny$l_{i_1j}$}] 
				(l1) [below of=h1, below=2mm] {};
				\node[main,  label={right:\tiny$f_{i_2j}$}] 
				(f2) [below of=b2, below=4mm] {};
				\node[main,  label={right:\tiny$g_{i_2j}$}] 
				(g2) [below of=f2, below=2mm] {};
				\node[main,  label={right:\tiny$h_{i_2j}$}] 	
				(h2) [below of=g2, below=2mm] {};
				\node[main,  label={right:\tiny$l_{i_2j}$}] 
				(l2) [below of=h2, below=2mm] {};
				\node[main,  label={right:\tiny$f_{i_3j}$}] 
				(f3) [below of=b3, below=4mm] {};
				\node[main,  label={right:\tiny$g_{i_3j}$}] 
				(g3) [below of=f3, below=2mm] {};
				\node[main,  label={right:\tiny$h_{i_3j}$}] 	
				(h3) [below of=g3, below=2mm] {};
				\node[main,  label={right:\tiny$l_{i_3j}$}] 
				(l3) [below of=h3, below=2mm] {};

				\draw[\zerocolor] (v1) -- (u1)  
				node[near start, fill=white, scale=0.5] {1}
				node[near end, fill=white, scale=0.5] {2};
				\draw[\matchingcolor, \thickedge] (u1) -- (t1)  
				node[near start, fill=white, scale=0.5] {1}
				node[near end, fill=white, scale=0.5] {3};
				\draw[\zerocolor] (v2) -- (u2)  
				node[near start, fill=white, scale=0.5] {1}
				node[near end, fill=white, scale=0.5] {2};
				\draw[\matchingcolor, \thickedge] (u2) -- (t2)  
				node[near start, fill=white, scale=0.5] {1}
				node[near end, fill=white, scale=0.5] {3};
				\draw[\zerocolor] (v3) -- (u3)  
				node[near start, fill=white, scale=0.5] {1}
				node[near end, fill=white, scale=0.5] {2};
				\draw[\matchingcolor, \thickedge] (u3) -- (t3)  
				node[near start, fill=white, scale=0.5] {1}
				node[near end, fill=white, scale=0.5] {3};
				\draw[\matchingcolor, \thickedge] (o) -- (p)  
				node[near start, fill=white, scale=0.5] {1}
				node[near end, fill=white, scale=0.5] {2};
				\draw[\matchingcolor, \thickedge] (q) -- (r)  
				node[near start, fill=white, scale=0.5] {2}
				node[near end, fill=white, scale=0.5] {2};
				\draw[\matchingcolor, \thickedge] (x) -- (y)  
				node[near start, fill=white, scale=0.5] {1}
				node[near end, fill=white, scale=0.5] {1};
				
				\draw[\blockingcolor, dotted, \thickedge] (p) -- (q)  
				node[near start, fill=white, scale=0.5] {1}
				node[near end, fill=white, scale=0.5] {1};
				\draw[\zerocolor] (r) -- (u1)  
				node[near start, fill=white, scale=0.5] {1}
				node[near end, fill=white, scale=0.5] {3};
				\draw[\zerocolor] (t1) -- (u2)  
				node[near start, fill=white, scale=0.5] {2}
				node[near end, fill=white, scale=0.5] {3};
				\draw[\zerocolor] (t2) -- (u3)  
				node[near start, fill=white, scale=0.5] {2}
				node[near end, fill=white, scale=0.5] {3};
				\draw[\zerocolor] (t3) -- (x)  
				node[near start, fill=white, scale=0.5] {2}
				node[near end, fill=white, scale=0.5] {2};
				\draw[\zerocolor] (y) -- (z)  
				node[near start, fill=white, scale=0.5] {2}
				node[near end, fill=white, scale=0.5] {1};

				\draw[\zerocolor] (v'1) -- (u'1)  
				node[near start, fill=white, scale=0.5] {1}
				node[near end, fill=white, scale=0.5] {2};
				\draw[\matchingcolor, \thickedge] (u'1) -- (t'1)  
				node[near start, fill=white, scale=0.5] {1}
				node[near end, fill=white, scale=0.5] {3};
				\draw[\zerocolor] (v'2) -- (u'2)  
				node[near start, fill=white, scale=0.5] {1}
				node[near end, fill=white, scale=0.5] {2};
				\draw[\matchingcolor, \thickedge] (u'2) -- (t'2)  
				node[near start, fill=white, scale=0.5] {1}
				node[near end, fill=white, scale=0.5] {3};
				\draw[\zerocolor] (v'3) -- (u'3)  
				node[near start, fill=white, scale=0.5] {1}
				node[near end, fill=white, scale=0.5] {2};
				\draw[\matchingcolor, \thickedge] (u'3) -- (t'3)  
				node[near start, fill=white, scale=0.5] {1}
				node[near end, fill=white, scale=0.5] {3};
				\draw[\matchingcolor, \thickedge] (o') -- (p')  
				node[near start, fill=white, scale=0.5] {1}
				node[near end, fill=white, scale=0.5] {2};
				\draw[\matchingcolor, \thickedge] (q') -- (r')  
				node[near start, fill=white, scale=0.5] {2}
				node[near end, fill=white, scale=0.5] {2};
				\draw[\matchingcolor, \thickedge] (x') -- (y')  
				node[near start, fill=white, scale=0.5] {1}
				node[near end, fill=white, scale=0.5] {1};
				
				\draw[\blockingcolor, dotted, \thickedge] (p') -- (q')  
				node[near start, fill=white, scale=0.5] {1}
				node[near end, fill=white, scale=0.5] {1};
				\draw[\zerocolor] (r') -- (u'1)  
				node[near start, fill=white, scale=0.5] {1}
				node[near end, fill=white, scale=0.5] {3};
				\draw[\zerocolor] (t'1) -- (u'2)  
				node[near start, fill=white, scale=0.5] {2}
				node[near end, fill=white, scale=0.5] {3};
				\draw[\zerocolor] (t'2) -- (u'3)  
				node[near start, fill=white, scale=0.5] {2}
				node[near end, fill=white, scale=0.5] {3};
				\draw[\zerocolor] (t'3) -- (x')  
				node[near start, fill=white, scale=0.5] {2}
				node[near end, fill=white, scale=0.5] {2};
				\draw[\zerocolor] (y') -- (z')  
				node[near start, fill=white, scale=0.5] {2}
				node[near end, fill=white, scale=0.5] {1};
				
				\draw[\zerocolor] (t1) -- (a1)  
				node[near start, fill=white, scale=0.5] {1};
				\draw[\zerocolor] (t'1) -- (a1)  
				node[near start, fill=white, scale=0.5] {1};
				\draw[\zerocolor] (t2) -- (a2)  
				node[near start, fill=white, scale=0.5] {1};
				\draw[\zerocolor] (t'2) -- (a2)  
				node[near start, fill=white, scale=0.5] {1};
				\draw[\zerocolor] (t3) -- (a3)  
				node[near start, fill=white, scale=0.5] {1};
				\draw[\zerocolor] (t'3) -- (a3)  
				node[near start, fill=white, scale=0.5] {1};
				
				\draw[\matchingcolor, \thickedge] (a1) -- (b1)  
				node[near start, fill=white, scale=0.5] {1}
				node[near end, fill=white, scale=0.5] {1};
				\draw[\matchingcolor, \thickedge] (a2) -- (b2)  
				node[near start, fill=white, scale=0.5] {1}
				node[near end, fill=white, scale=0.5] {1};
				\draw[\matchingcolor, \thickedge] (a3) -- (b3)  
				node[near start, fill=white, scale=0.5] {1}
				node[near end, fill=white, scale=0.5] {1};
				
				\draw[\zerocolor] (b1) -- (f1)  
				node[near end, fill=white, scale=0.5] {1};
				\draw[\zerocolor] (b2) -- (f2)  
				node[near end, fill=white, scale=0.5] {1};
				\draw[\zerocolor] (b3) -- (f3)  
				node[near end, fill=white, scale=0.5] {1};
				
				\draw[\matchingcolor, \thickedge] (f1) -- (g1)  
				node[near start, fill=white, scale=0.5] {2}
				node[near end, fill=white, scale=0.5] {2};
				\draw[\blockingcolor, dotted, \thickedge] (g1) -- (h1)  
				node[near start, fill=white, scale=0.5] {1}
				node[near end, fill=white, scale=0.5] {1};
				\draw[\matchingcolor, \thickedge] (h1) -- (l1)  
				node[near start, fill=white, scale=0.5] {2}
				node[near end, fill=white, scale=0.5] {1};
				\draw[\matchingcolor, \thickedge] (f2) -- (g2)  
				node[near start, fill=white, scale=0.5] {2}
				node[near end, fill=white, scale=0.5] {2};
				\draw[\blockingcolor, dotted, \thickedge] (g2) -- (h2)  
				node[near start, fill=white, scale=0.5] {1}
				node[near end, fill=white, scale=0.5] {1};
				\draw[\matchingcolor, \thickedge] (h2) -- (l2)  
				node[near start, fill=white, scale=0.5] {2}
				node[near end, fill=white, scale=0.5] {1};
				\draw[\matchingcolor, \thickedge] (f3) -- (g3)  
				node[near start, fill=white, scale=0.5] {2}
				node[near end, fill=white, scale=0.5] {2};
				\draw[\blockingcolor, dotted, \thickedge] (g3) -- (h3)  
				node[near start, fill=white, scale=0.5] {1}
				node[near end, fill=white, scale=0.5] {1};
				\draw[\matchingcolor, \thickedge] (h3) -- (l3)  
				node[near start, fill=white, scale=0.5] {2}
				node[near end, fill=white, scale=0.5] {1};
			\end{tikzpicture}
			\caption{Subgraph $G_{C_j}$, where $C_j=(X_{i_1}\lor X_{i_2} \lor X_{i_3})$. The matching edges are \matchingcolor, while the zero edges are \zerocolor, and the blocking edges are \blockingcolor. The unmatched nodes are green. On the edges, the number indicates the preference (see the description of Fig. 1).}
			\label{fig:subgraph_for_Cj}
		\end{figure}	
		
		In order to prove Theorem \ref{thm:bipartite_NPhard}, we will establish the following lemma. 
		\begin{lem}\label{lem:4k_eliminative_ifandonlyif_satisfied}
			The minimum size eliminative set of nodes in $G$ has a size of $4k$ if and only if $\Phi$ can be satisfied.
		\end{lem}
		\begin{proof}
			First, we will start with the following claim. 
			
			\begin{claim}\label{clm:list_of_blocking_paths}
				The auxiliary graph $G$ contains only the following blocking structures.
				\begin{align}
					\intertext{A blocking path in $G_{C_j}\cup G_{C_l}$ from an unmatched node $v_{ij}$ or $v'_{ij}$ to a blocking edge $g_{il}h_{il}$.}
					&\langle v^{(\prime)}_{ij}, u^{(\prime)}_{ij}, t^{(	\prime)}_{ij}, a_{i}, b_{i}, f_{il}, g_{il}, h_{il}\rangle \quad \text{for any $i\in\{1,2,\dots n\}, j, l \in cl(i)$ }  \label{blocking_path:fgh1}\\
					\intertext{A blocking path in $G_{C_j}\cup G_{C_l}$ from an unmatched node $v^{(\prime)}_{i_{1}j}$ or $v^{(\prime)}_{i_{2}j}$ to a blocking edge $g_{i_2l}h_{i_2l}$ or $g_{i_3l}h_{i_3l}$, respectively.}
					&\langle v^{(\prime)}_{i_{k-1}j}, u^{(\prime)}_{i_{k-1}j}, t^{(\prime)}_{i_{k-1}j}, u^{(\prime)}_{i_kj}, t^{(\prime)}_{i_kj}, a_{i_k}, b_{i_k}, f_{i_kl}, g_{i_kl}, h_{i_kl}\rangle \text{ for any $i\in\{1,2,\dots n\}, j, l\in cl(i_k)$, $k\in\{2, 3\}$ }\\
					\intertext{A blocking path in $G_{C_j}\cup G_{C_l}$ from an unmatched node $v_{i_{1}j}$ or $v'_{i_{1}j}$ to a blocking edge $g_{i_3l}h_{i_3l}$.}
					&\langle v^{(\prime)}_{i_{1}j}, u^{(\prime)}_{i_{1}j}, t^{(\prime)}_{i_{1}j}, u^{(\prime)}_{i_2j}, t^{(\prime)}_{i_2j}, u^{(\prime)}_{i_3j}, t^{(\prime)}_{i_3j}, a_{i_3}, b_{i_3}, f_{i_3l}, g_{i_3l}, h_{i_3l}\rangle \quad \text{for any $j, l\in cl(i_3)$}\\
					\intertext{A blocking path in $G_{C_j}\cup G_{C_l}$ from a blocking edge $p_{j} q_j$ or $p'_{j} q'_j$ to another blocking edge $g_{il}h_{il}$.}
					&\langle p^{(\prime)}_{j}, q^{(\prime)}_j, r^{(\prime)}_j, u^{(\prime)}_{i_1j}, t^{(\prime)}_{i_1j}, a_{i_1}, b_{i_1}, f_{i_1l}, g_{i_1l}, h_{i_1l}\rangle \quad \text{for any $j, l\in cl(i_1)$}\\
					&\langle p^{(\prime)}_{j}, q^{(\prime)}_j, r^{(\prime)}_j, u^{(\prime)}_{i_1j}, t^{(\prime)}_{i_1j},u^{(\prime)}_{i_{2}j},  t^{(\prime)}_{i_{2}j}, a_{i_2}, b_{i_2}, f_{i_2l}, g_{i_2l}, h_{i_2l}\rangle  \quad \text{for any $j, l\in cl(i_2)$} \\
					&\langle p^{(\prime)}_{j}, q^{(\prime)}_j, r^{(\prime)}_j, u^{(\prime)}_{i_1j}, t^{(\prime)}_{i_1j},u^{(\prime)}_{i_{2}j},  t^{(\prime)}_{i_{2}j}, u^{(\prime)}_{i_{3}j},  t^{(\prime)}_{i_{3}j}, a_{i_3}, b_{i_3}, f_{i_3l}, g_{i_3l}, h_{i_3l}\rangle \quad  \text{for any $j, l\in cl(i_3)$}\label{blocking_path:fgh4} \\
					\intertext{A blocking path in $G_{C_j}$ from a blocking edge $p_{j} q_j$ or $p'_{j} q'_j$ to an unmatched node $z_j$ or $z'_j$, respectively.}
					&\langle p^{(\prime)}_j, q^{(\prime)}_j, r^{(\prime)}_j, u^{(\prime)}_{i_1j},  t^{(\prime)}_{i_{1}j}, u^{(\prime)}_{i_{2}j},  t^{(\prime)}_{i_{2}j}, u^{(\prime)}_{i_{3}j},  t^{(\prime)}_{i_{3}j}, x^{(\prime)}_{j}, y^{(\prime)}_j, z^{(\prime)}_j\rangle  \quad \text{ for any }  \label{item:last_blocking_path}
				\end{align}
			\end{claim}
			\begin{claimproof}
				It is clear that these paths are blocking paths. 
				
				Let $B$ be a blocking structure that contains $a_ib_i$  for any $i\in\{1,2,\dots n\}$. 
				By the construction, $a_ib_i$ is an internal edge in $B$. Then, there is a $j\in cl(i)$, such that $B$ also contains $t_{ij}a_i$ or $t'_{ij}a_i$. Similarly, there is $l\in cl(i)$, such that $b_i f_{il}$ is also part of $B$.
				Therefore, $B$ ends in the blocking edge $g_{il} h_{il}$. Because every path that starts with the edge $h_{il} g_{il}$ and ends at  $z^{(\prime)}_j$ has even length (including the edge $h_{il} g_{il}$), there is no alternating path between them. Therefore, the other end of $B$ is either the blocking edge $p^{(\prime)}_jq^{(\prime)}_j$ or an unmatched node $v^{(\prime)}_{i_kj}$ for $X_{i_k}\in C_j$. 
				Thus, $B$ is one of the blocking paths above, and there is no other blocking structure in the graph that contains $a_ib_i$ for any $i\in\{1,2,\dots n\}$.
				
				Let $B$ be a blocking structure in $G$, such that it does not contain $a_ib_i$ for any $i\in \{1, 2, \dots n \}$.
				Every blocking structure containing $g_{ij} h_{ij}$ for some $i\in\{1,2,\dots n\}, j\in \{1,2,\dots k\}$ also includes the matching edge $a_ib_i$. Thus, $B$ does not contain $g_{ij} h_{ij}$. 
				It is clear that every blocking structure contains at least one blocking edge, \ie at least one edge from \eqref{eq:blocking_edges}. Therefore, $B$ contains either $p_jq_j$ or $p'_jq'_j$, where $C_j=(X_{i_1}\lor X_{i_2}\lor X_{i_{3}})$.
				
				Since there is no cycle in $G$ containing  $p_jq_j$ or $p'_jq'_j$, there is no blocking cycle in the graph. Therefore, $B$ is a path that starts with $p^{(\prime)}_jq^{(\prime)}_j$.
				Since $a_ib_i\notin B$, it ends at an unmatched node that is either $z^{(\prime)}_j$ or $v^{(\prime)}_{i_kj}$ for $k\in\{1,2,3\}$. 
				Because every path that starts with the edge $p^{(\prime)}_j q^{(\prime)}_j$ and ends at  $v^{(\prime)}_{i_kj}$ has even length (including the edge $p^{(\prime)}_j q^{(\prime)}_j$) for any $k\in\{1,2,3\}$, there is no alternating path between them. Therefore, $P$ ends at $z^{(\prime)}_j$ and it is a path described in \eqref{item:last_blocking_path}.		
			\end{claimproof}
			
			As a consequence, we get the following. 
			\begin{obs}\label{obs:blocking_paths}
				Let $B$ be a blocking structure in the auxiliary graph $G$. Then, $B$ contains either $\langle t_{ij} , a_i, b_i, f_{il}, g_{il}, h_{il}\rangle$ or  $\langle t'_{ij}, a_i, b_i, f_{il}, g_{il}, h_{il} \rangle$ as a subpath for some $j, l\in cl(i)$, or $B$ is one of the following blocking paths, where $C_j=(X_{i_1}\lor X_{i_2}\lor X_{i_3})$.
				\begin{equation}
					\begin{split}
						&\langle p_j, q_j, r_j, u_{i_1j},  t_{i_{1}j}, u_{i_{2}j},  t_{i_{2}j}, u_{i_{3}j},  t_{i_{3}j}, x_{j}, y_j, z_j\rangle \\
						&\langle p'_j, q'_j, r'_j, u'_{i_1j},  t'_{i_{1}j}, u'_{i_{2}j},  t'_{i_{2}j}, u'_{i_{3}j},  t'_{i_{3}j}, x'_{j}, y'_j, z'_j \rangle 
					\end{split} \label{eq:blocking_paths_without_aibi}
				\end{equation}
			\end{obs}
			
			Let us examine the minimal eliminative sets within $G$.
			
			\begin{claim} \label{clm:K_contains_only_t_and_f}
				There exists a minimum size eliminative set of nodes in $G$  that is part of
				\begin{equation*}
					\{t_{ij}, t'_{ij}, f_{ij} \mid i\in \{1,2,\dots n\}, j\in cl(i)\}.
				\end{equation*}
			\end{claim}
			\begin{claimproof}
				By Observation \ref{obs:no_unmatched_and_matchingfavourite}, a minimum size eliminative set does not contain the following nodes. 
				\begin{equation*}
					\{a_i, b_i, u^{(\prime)}_{ij}, v^{(\prime)}_{ij},  k_{ij}, o^{(\prime)}_j, r^{(\prime)}_j, x^{(\prime)}_j, y^{(\prime)}_j, z^{(\prime)}_j, \mid i\in \{1, 2 \dots n\}, j\in cl(i)\}.
				\end{equation*}
				
				By Observation \ref{obs:blocking_paths}, if a blocking structure contains the blocking edge $g_{ij} h_{ij}$, then $b_i f_{ij}$ is also part of this blocking structure for any $i\in \{1, 2 \dots n\}, j\in cl(i)$. Therefore, $f_{ij}$  eliminates the same blocking structures as $g_{ij}$ or $h_{ij}$. Then we can assume that a minimum size eliminative set of nodes does not contain $g_{ij}$ or $h_{ij}$ for any $i\in \{1, 2 \dots n\}, j\in cl(i)$.
				Similarly, by Claim \ref{clm:list_of_blocking_paths}, if a blocking structure contains the blocking edge $p_{j} q_{j}$ or $p'_{j} q'_{j}$, then $t_{i_1j}$ or $t'_{i_1j}$ is also part of it and $t_{i_1j}$ or $t'_{i_1j}$ eliminates this blocking structure. Thus, we can assume that  $p^{(\prime)}_j, q^{(\prime)}_j$ are not part of a minimum size eliminative set for any $j\in\{1, 2, \dots k\}$.
			\end{claimproof}
			
			From now, let $\goodset$ be a minimal eliminative set of nodes, such that 
			\begin{equation}\label{eq:K_contains_only_tf}
				\goodset \subseteq \{t_{ij}, t'_{ij}, f_{ij} \mid i\in \{1,2,\dots n\}, j\in cl(i)\}.
			\end{equation}
			
			\begin{claim} \label{clm:t_or_f_are_selected}
				At least one of the following holds true for any $i\in \{1,2,3 \dots n\}$. 
				\begin{equation}\label{eq:condition_to_variable_be_true}
					\{t_{ij}, t'_{ij} \mid j \in cl(i)\} \subseteq \goodset
				\end{equation}
				or
				\begin{equation}\label{eq:condition_to_variable_be_false}
					\{ f_{ij} \mid j \in cl(i) \} \subseteq \goodset
				\end{equation}
			\end{claim}
			\begin{claimproof}
				Let us assume that $\{ f_{ij} \mid j \in cl(i) \} \nsubseteq \goodset$ for an index $i \in \{1,2,\dots n\}$, otherwise, the Lemma holds true. Thus, there exists an index $l\in cl(i)$, such that $f_{il}\notin \goodset$. To finish the proof, it is enough to show that $\{t_{ij}, t'_{ij} \mid j \in cl(i)\} \subseteq \goodset$.
				Let us indirectly assume the existence of an index  $j\in cl(i)$, such that $t_{ij}\notin \goodset$. The situation when $t'_{ij}\notin \goodset$ can be handled similarly.
				Let us consider the following blocking path.
				\begin{equation*}
					P=\langle v_{ij}, u_{ij}, t_{ij}, a_{i}, b_{i}, f_{il}, g_{il}, h_{il}\rangle
				\end{equation*}
				By the indirect assumption and the condition of \eqref{eq:K_contains_only_tf}, the path $P$ does not intersect $\goodset$. Thus, $P$ is not eliminated by $\goodset$, which is a contradiction, since $\goodset$ is an eliminative set of nodes. 
			\end{claimproof}
			
			\begin{claim} \label{clm:G'j_need_at_least_4}
				Let $\goodset_j= \goodset\cap G_{C_j}$, where $j\in\{1,2,3\dots k\}$. Then $|\goodset_j|\geq 4$ holds and $|\goodset_j|= 4$ if and only if $\goodset_j$ is one of the following sets.
				\begin{align}
					\{t_{i_{1}j}, t'_{i_{1}j}, f_{i_{2}j}, f_{i_{3}j} \} \label{subset:minimumsubset_in_Gj1}\\
					\{f_{i_{1}j}, t_{i_{2}j}, t'_{i_{2}j},  f_{i_{3}j} \} \\
					\{f_{i_{1}j},  f_{i_{2}j}, t_{i_{3}j}, t'_{i_{3}j} \} \label{subset:minimumsubset_in_Gj3}
				\end{align}
			\end{claim}
			\begin{claimproof}
				Since $\goodset$ is an eliminative set of nodes, it eliminates all the blocking structures within $G_{C_j}$. In particular, it eliminates the following four disjoint blocking structures in $G_{C_j}$.
				\begin{itemize}
					\item $\langle v_{i_{1}j}, u_{i_{1}j}, t_{i_{1}j}, a_{i_1}, b_{i_1}, f_{i_{1}j}, g_{i_{1}j}, h_{i_{1}j} \rangle $ 
					\item $\langle v_{i_{2}j}, u_{i_{2}j}, t_{i_{2}j}, a_{i_2}, b_{i_2}, f_{i_{2}j}, g_{i_{2}j}, h_{i_{2}j} \rangle $
					\item $\langle v_{i_{3}j}, u_{i_{3}j}, t_{i_{3}j}, a_{i_3}, b_{i_3}, f_{i_{3}j}, g_{i_{3}j}, h_{i_{3}j} \rangle$
					\item $\langle p'_j, q'_j, r'_j, u'_{i_1j},  t'_{i_{1}j}, u'_{i_{2}j},  t'_{i_{2}j}, u'_{i_{3}j},  t'_{i_{3}j}, x'_{j}, y'_j, z'_j \rangle$
				\end{itemize}
				Therefore, $\goodset_j$ contains at least one node from each of these paths. This proves the first part of the claim.
				
				For the second part, let us assume that $|\goodset_j|=4$. Due to Claim \ref{clm:t_or_f_are_selected}, $t_{i_{k}j}, t'_{i_{k}j}$ or $f_{i_{k}j}$ are part of $\goodset_j$ for any $k\in\{1, 2, 3\}$. Let $q$ be the size of $\{ f_{i_1j}, f_{i_2j}, f_{i_3j}\} \cap \goodset_j$.
				
				\textbf{Case 1: $q=3$} \\
				Thus, $\{f_{i_{1}j}, f_{i_{2}j}, f_{i_{3}j}\}\subseteq \goodset_j$ holds. 
				The following two blocking paths are disjoint and do not include any of these three nodes.
				\begin{itemize}
					\item  $\langle p_j, q_j, r_j, u_{i_1j},  t_{i_{1}j}, u_{i_{2}j},  t_{i_{2}j}, u_{i_{3}j},  t_{i_{3}j}, x_{j}, y_j, z_j \rangle $
					\item  $\langle p'_j, q'_j, r'_j, u'_{i_1j},  t'_{i_{1}j}, u'_{i_{2}j},  t'_{i_{2}j}, u'_{i_{3}j},  t'_{i_{3}j}, x'_{j}, y'_j, z'_j  \rangle$
				\end{itemize}
				Since $\goodset_j$ is eliminative, it contains at least one node from each of these paths and $|\goodset_j|\geq 5$. This is a contradiction, because $|\goodset_j|= 4$.
				
				\textbf{Case 2: $q\leq 1$} \\
				Without loss of generality, we can assume that $f_{i_{1}j}, f_{i_{2}j}\notin \goodset_j$.
				By Claim \ref{clm:t_or_f_are_selected}, we get that $\{ t_{i_{1}j}, t'_{i_{1}j}, t_{i_{2}j}, t'_{i_{2}j} \} \subset \goodset_j$. Moreover, either  $\{ t_{i_{3}j}, t'_{i_{3}j} \} \subset \goodset_j$ or $ f_{i_{3}j} \in \goodset_j$ holds.
				Thus, the size of $\goodset_j$ is at least $5$, which is a contradiction. 
				
				Therefore, the only possible case is when $q=2$. Then, by Claim \ref{clm:t_or_f_are_selected}, $\goodset_j$ is one of the sets described in \eqref{subset:minimumsubset_in_Gj1}-\eqref{subset:minimumsubset_in_Gj3}. It is clear that these subsets eliminate the blocking structures in $G_{C_j}$.
			\end{claimproof}
			
			Using \eqref{eq:K_contains_only_tf} and Claim \ref{clm:G'j_need_at_least_4}, we obtain the following.
			
			\begin{cor} \label{cor:minimum_is_at_least_4k}
				The subsets $\goodset\cap G_{C_j}$ and $\goodset\cap G_{C_l}$ are disjoint for any $j,l \in\{1,2,3\dots k\}$ and 
				\begin{equation*}
					|\goodset|\geq 4k,
				\end{equation*}
				where $k$ is the number of clauses in $\Phi$.
			\end{cor}
			
			Using Claim \ref{clm:G'j_need_at_least_4} and Corollary \ref{cor:minimum_is_at_least_4k}, we obtain the following.
			\begin{obs}\label{obs:minimal_set_is_one_of_following}
				If $\goodset$ is a minimal eliminative set of nodes as in \eqref{eq:K_contains_only_tf}, $|\goodset|=4k$, then 
				$\goodset\cap G_{C_j}$ is one of the subsets in (\ref{subset:minimumsubset_in_Gj1})-(\ref{subset:minimumsubset_in_Gj3}) for any $j\in\{1,2,3\dots k\}$.
			\end{obs}
			
			\begin{claim} \label{clm:if_there_is_4_then_Phi}
				If there exists an eliminative set of size $4k$, then $\Phi$ can be satisfied.
			\end{claim}
			\begin{claimproof}
				Let $\goodset$ be an eliminative set of size $4k$. By Claim \ref{clm:K_contains_only_t_and_f}, let us assume that \eqref{eq:K_contains_only_tf} holds. 
				
				Let us fix an index $i\in\{1,2,3 \dots n\}$. Due to Observation \ref{obs:minimal_set_is_one_of_following}, whenever $t_{ij}, t'_{ij}\in K$ holds for some $j\in cl(i)$, then it follows that $f_{ij}\notin K$. Thus, using Claim \ref{clm:K_contains_only_t_and_f}, we have that \eqref{eq:condition_to_variable_be_true} is satisfied. This implies that for any $j\in cl(i)$, we have that $t_{ij}, t'_{ij}\in K$ and $f_{ij}\notin K$ according to Observation \ref{obs:minimal_set_is_one_of_following}.  A similar statement is true whenever $f_{ij}\in K$ holds for some $j\in cl(i)$.
				
				Therefore, exactly one of the conditions \eqref{eq:condition_to_variable_be_true} and \eqref{eq:condition_to_variable_be_false} holds for any $i\in\{1,2,3 \dots n\}$.
				Let us define the following assignment to the variables in $\Phi$. If condition \eqref{eq:condition_to_variable_be_true} holds, then the variable $X_i$ is assigned to "TRUE"; otherwise, it is assigned to "FALSE". 
				By Observation \ref{obs:minimal_set_is_one_of_following}, $\goodset\cap G_{C_j}$ is one of the subsets (\ref{subset:minimumsubset_in_Gj1})-(\ref{subset:minimumsubset_in_Gj3}) for any $j\in\{1,2,3\dots k\}$. 
				Therefore, exactly one variable is assigned to TRUE in each clause, and the assignment defined above is a satisfying assignment for $\Phi$.
				
			\end{claimproof}
			
			\begin{claim} \label{clm:if_Phi_then_there_is_4k}
				If there exists a satisfying assignment for $\Phi$, then there exists an eliminative set of nodes of size $4k$.
			\end{claim}
			\begin{claimproof}
				Let us consider a satisfying assignment for $\Phi$ and define the following two subsets of indices. 
				\begin{align*}
					T = \{i \mid X_i \text{ is assigned to "TRUE"}\} \\
					F = \{i \mid X_i \text{ is assigned to "FALSE"}\} 
				\end{align*}   
				Let us consider the following set of nodes in $G$.
				\begin{equation*}
					\goodset = \{ t_{ij}, t'_{ij} \mid  i\in T, j\in cl(i)\} \cup  \{ f_{ij} \mid  i\in F, j\in cl(i)\} 
				\end{equation*}
				Since there is exactly one variable assigned to "TRUE" in every clause, we have $|\goodset\cap G_{C_j}|=4$ for any $j\in \{1,2,\dots k\}$. Since $\goodset\cap G_{C_j}$ and $\goodset\cap G_{C_l}$ are disjoint for any $j, l\in\{1,2,3\dots k\}$, the size of $\goodset$ is $4k$.
				
				In the following, we will show that $\goodset$ is an eliminative set of nodes in $G$.
					Let $B$ be a blocking structure in $G$, and we show that it is eliminated by $\goodset$. 
					
					Due to Observation \ref{obs:blocking_paths}, if $B$ contains the edge $a_ib_i$ for $i\in \{1, 2, \dots n\}$, then $t^{(\prime)}_{ij}a_i$ and $b_i f_{il}$ are also part of $B$ for some $j,l \in cl(i)$. 
					By the definition of $\goodset$, either $f_{il}\in \goodset$ or $t_{ij'},t'_{ij'}\in \goodset$ holds depending on whether $X_i$ is assigned to TRUE or FALSE. Therefore, $B$ is eliminated by $\goodset$.
					
					The remaining case is when $B$ does not contain $a_ib_i$ for any $i\in \{1, 2, \dots n\}$. By Observation \ref{obs:blocking_paths}, $B$ is one of the paths described in \eqref{eq:blocking_paths_without_aibi}.
					
					Since one of $X_{i_1}, X_{i_2}, X_{i_3}$ is assigned to "TRUE", we have that one of $\{t^{(\prime)}_{i_{1}j}, t^{(\prime)}_{i_{2}j}, t^{(\prime)}_{i_{3}j}\}$ is part of $\goodset$ and $B$ is eliminated. Therefore, $\goodset$ eliminates every blocking structure in $G$.
				
				In summary, the set $\goodset$ is an eliminative set of size $4k$, and this finishes the proof of Claim \ref{clm:if_Phi_then_there_is_4k}.
			\end{claimproof}
			
			By combining Corollary \ref{cor:minimum_is_at_least_4k} with Claims \ref{clm:if_there_is_4_then_Phi} and \ref{clm:if_Phi_then_there_is_4k}, we obtain Lemma \ref{lem:4k_eliminative_ifandonlyif_satisfied}, \ie there is an eliminative set of size $4k$ if and only if $\Phi$ can be satisfied.
		\end{proof}
		
		\begin{proof}[Proof of Theorem \ref{thm:bipartite_NPhard}]
			Lemma \ref{lem:4k_eliminative_ifandonlyif_satisfied}, provides a polynomial-time reduction from the the $1$-in-$3$-SAT$+$ problem to Problem \ref{prob:inverse_roommates} with a bipartite graph and a uniform cost function. As the $1$-in-$3$-SAT$+$ problem is NP-hard, it proves the NP-hardness of the Popular Matching Problem with a bipartite graph and a uniform cost function, \ie Theorem \ref{thm:bipartite_NPhard} is proven.
		\end{proof}

		
		Let us note that, the path $\langle v_{i_3j}, u_{i_3j}, t_{i_3j}, x_j, y_j, z_j\rangle$ is an augmenting path for the constructed matching for any $ C_j=(X_{i_1}\lor X_{i_2}\lor X_{i_3})$. (see Fig. \ref{fig:subsubgraph_for_Cj_with_l}.) Thus, we get the following observation. 
		\begin{obs}\label{obs:nonmaximalmatchinginG}
			The constructed matching is not a maximum size matching in the graph $G$.
		\end{obs}
		
		Finally, let us consider the Planar Cubic $1$-in-$3$ SAT+ problem. In this problem, a $3$-CNF formula without negated variables is given, where each variable appears in exactly three clauses, and the incidence graph is planar. The objective is to determine whether a satisfying assignment exists such that exactly one variable is true in each clause. This problem is known to be NP-hard \cite{cubicnphard}. When every variable appears in exactly three clauses, the maximum degree of our constructed auxiliary graph is $7$. Consequently, the following statement can be established analogously to Theorem \ref{thm:bipartite_NPhard}, using the NP-hardness of Planar Cubic $1$-in-$3$ SAT+.
		SAT+ problem.
		\begin{cor}
			The Inverse Popular Matching problem (Problem \ref{prob:inverse_roommates}) is NP-hard even when restricted to bipartite graphs with maximum degree $7$ and $c\equiv 1$.
		\end{cor}

	
	\section{Inverse Bipartite Popular Matching Problem with Maximal Matching} \label{sec:bipartite_with_maximal}
	
	In the proof of Theorem \ref{thm:bipartite_NPhard}, the constructed matching is not a maximum size matching in the graph. 
	This section presents a polynomial algorithm to find a minimum cost eliminative set in bipartite graphs provided that the input matching is of maximum size.  Namely, we solve the following problem.  
	\begin{prob}[\textbf{Inverse Bipartite Popular Matching problem with maximal matching}]\label{prob:inverse_bipartite_with_maxmatching}
		Input: bipartite graph $G=(S, T, E)$, maximum size matching $M\subseteq E$, preference list $<_{u}$ for each $u\in S\cup T$ and cost function $c:S\cup T \rightarrow \mathbb{N}$. \\
		Find a minimum cost eliminative set of nodes.
	\end{prob}
	
	To begin with, we examine the problem and the modifications that occur on the graph $G_M$ when a preference list is altered. Then, the problem is converted into a more practical equivalent form to discuss the algorithm (see Sec. \ref{subsec:bipartite_transformed_problem}). Subsequently, the algorithm is addressed in Section \ref{subsec:alg_for_max}. The core idea of this method is to
	create a network graph with a source $s$ and a sink $t$, then establish that the minimum $s$-$t$ cut of this graph is equivalent to the optimal solution of the above mentioned transformed version of the Problem \ref{prob:inverse_bipartite_with_maxmatching}. 
	
	Let $(G, M, <, c)$ be an instance of Problem \ref{prob:inverse_bipartite_with_maxmatching}, where $G=(S\cup T, E)$ is a bipartite graph, $M\subseteq E$ is a maximum size matching in $G$ and $c(v)>0$ for any $v\in S\cup T$. 
	By Theorem \ref{thm:popularity_characterization}, a matching $M$ is popular if and only if there is no blocking structure in $G_{M}$. 
	Due to Observation \ref{obs:no_unmatched_and_matchingfavourite}, only the matched nodes are considered to be part of an eliminative set. 
	Let us recall that $G^\goodset_M$ denotes the graph obtained by modifying the preferences in $\goodset$ according to Observation \ref{obs:changing_a_preference_list_means} and deleting the negative edges. 
	Let us examine the differences between $G_M$ and $G^\goodset_M$.
	When an edge becomes negative, it is deleted from the graph $G_{M}$. A zero edge is removed if its endpoints are matched and the preference list of the linked endpoint is changed.
	Note that a zero edge connected to an unmatched node is not linked to any of its endpoints, and it can never be deleted.
	A blocking edge is deleted from $G_{M}$ when both of its endpoints are matched, and they are part of $\goodset$. 
	A blocking edge $uv$ turns into a zero edge if the preference list is modified at a matched endpoint. If the other endpoint is also a matched node, the obtained zero edge is linked to it.
	In summary, changing the preferences at a matched node $v$ results in the following modifications on $G_{M}$. 
	\begin{itemize}
		\item Zero edges linked to $v$ are deleted from $G_{M}$.
		\item A blocking edge $uv$ is transformed into a zero edge. If $u$ is matched, the obtained zero edge $uv$ is linked to $u$.  If $u$ is unmatched, the obtained zero edge is not linked to any of its endpoints.
	\end{itemize}
		For a set of nodes $\goodset$, the graph $G^\goodset_M$ is obtained by applying the modifications described above to $G_{M}$ for each node in $\goodset$ one by one. 
		Using these observations, we can rephrase the problem without preferences as follows. 
	
	\subsection{Transformation of the problem} \label{subsec:bipartite_transformed_problem}
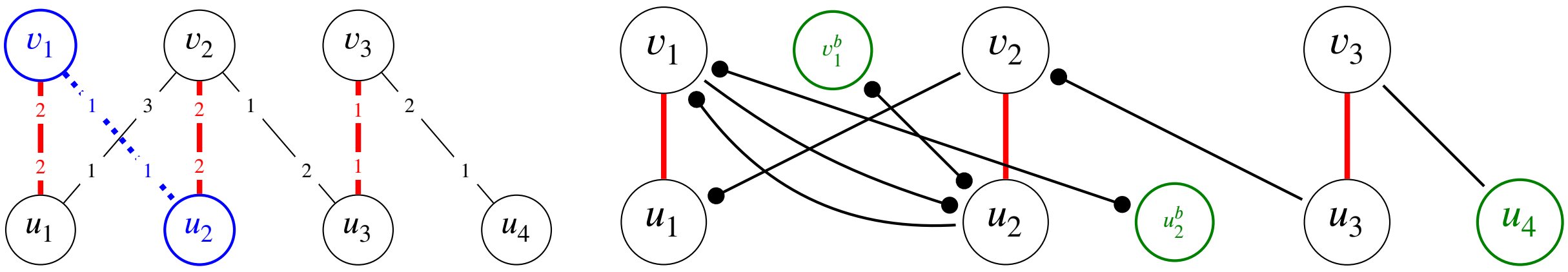
\begin{figure}
		\begin{subfigure}[b]{0.30\textwidth}
			\begin{tikzpicture}[scale=0.9, transform shape,  main/.style = {draw, circle}]
				\begin{scope}
					\node[main, \blockingcolor, thick] (1) {$v_1$}; 
					\node[main] (2) [right of=1, right=4mm] {$v_2$}; 
					\node[main] (3) [right of=2, right=4mm] {$v_3$}; 
					\node[main] (4) [below of=1, below=7mm] {$u_1$}; 
					\node[main, \blockingcolor,  thick] (5) [right of=4, right=4mm] {$u_2$}; 
					\node[main] (6) [right of=5, right=4mm] {$u_3$};
					\node[main] (7) [right of=6, right=4mm] {$u_4$};
					
					\draw[\matchingcolor, \thickedge] (1) -- (4)  node[near end, fill=white, scale=0.6] {2} 
					node[near start, fill=white, scale=0.6] {2};
					\draw[\matchingcolor, \thickedge] (2) -- (5) node[near start, fill=white, scale=0.6] {2} node[near end, fill=white, scale=0.6] {2};
					\draw[\matchingcolor, \thickedge] (3) -- (6) 	node[near start, fill=white, scale=0.6] {1} node[near end, fill=white, scale=0.6] {1};
					\draw[\blockingcolor, dotted, \thickedge] (1) -- (5) 	node[near start, fill=white, scale=0.6] {1} node[near end, fill=white, scale=0.6] {1};
					\draw[\zerocolor] (2) -- (4) 	node[near start, fill=white, scale=0.6] {3} node[near end, fill=white, scale=0.6] {1};
					\draw[\zerocolor] (2) -- (6) 	node[near start, fill=white, scale=0.6] {1} node[near end, fill=white, scale=0.6] {2};
					\draw[\zerocolor] (3) -- (7) 	node[near start, fill=white, scale=0.6] {2} node[near end, fill=white, scale=0.6] {1};
				\end{scope}
			\end{tikzpicture}
		\end{subfigure}
		\begin{subfigure}[b]{.70\textwidth}
			\raggedleft
			\begin{tikzpicture}[scale=1.1, transform shape,  main/.style = {draw, circle}, pil/.style={-{Circle[]}, thick, shorten <=2pt, shorten >=2pt}]
				\node[main] (v1) {$v_1$}; 
				\node[main, black!50!green,  thick] (bv1)  [right of=v1, right=2mm]  {\tiny$v^b_{1}$};
				\node[main] (v2)[right of=bv1, right=2mm] {$v_2$};  
				\node[main] (u1) [below of=v1, below=2mm] {$u_1$}; 
				\node[main] (u2) [below of=v2, below=2mm] {$u_2$}; 
				\node[main, black!50!green,  thick] (bu2)  [right of=u2, right= 2mm] {\tiny$u^b_{2}$};
				\node[main] (u3) [right of=bu2, right=2mm] {$u_3$};
				\node[main, black!50!green,  thick] (u4) [right of=u3, right=2mm] {$u_4$};
				\node[main] (v3) [above of=u3, above=2mm] {$v_3$}; 
				
				\draw[\matchingcolor, \thickedge] (v1) -- (u1) ;
				\draw[\matchingcolor, \thickedge] (v2) -- (u2);
				\draw[\matchingcolor, \thickedge] (v3) -- (u3);
				\draw[pil] (v2) -> (u1);
				\draw[pil] (u3) -> (v2);
				\draw[thick, shorten <=2pt, shorten >=2pt] (v3) -- (u4);
				\draw[pil] (v1)  edge[bend right=10]  (u2);
				\draw[pil] (u2)  edge[bend left=30] (v1);
				\draw[{Circle[]}-{Circle[]}, thick, shorten <=2pt, shorten >=2pt] (bv1) -- (u2);
				\draw[{Circle[]}-{Circle[]}, thick, shorten <=2pt, shorten >=2pt] (v1) -- (bu2);
			\end{tikzpicture} 	
		\end{subfigure}
		\caption{An example of Inverse Bipartite Popular Matching Problem with maximal matching and its transformed problem.
			In the original problem (left), the blocking nodes and edges are colored in \blockingcolor, while the matching edges are \matchingcolor. On the edges, the number indicates the preference (see the description of Fig. 1).
			In the transformed problem (right), the nodes in $X_S\cup X_T$ are colored in green, while the matching edges are \matchingcolor. If a black circle on an edge is near an endpoint, it indicates that the edge is linked to that node.}
		\label{fig:auxgraph_transformed_prob}
	\end{figure}

	In this section, we will transform an instance of Problem \ref{prob:inverse_bipartite_with_maxmatching} into a more useful form for the algorithm. The goal is to formulate an equivalent problem without preferences, only using the information that which endpoint(s) of an edge can eliminate it, presented through linking. 
	To define this converted problem, an auxiliary graph $G'$ is created below for $(G, M, <, c)$. (See Fig. \ref{fig:auxgraph_transformed_prob})
	
	Let $B$ and $U$ denote the blocking and unmatched nodes of $G$, respectively. Note that $B$ and $U$ are disjoint and $B\subseteq V(M)$. 
	The process of forming the auxiliary graph $G'$ begins with copying all nodes from $G$ and including all matching edges from $M$. Let us denote them as $v'$ for any $v\in S\cup T$ and $M'$, respectively. The blocking nodes are duplicated, and their duplicate is denoted by $v^b$. The key is to represent each blocking node $v$ by a pair of nodes $(v', v^b)$ in $G'$ and show that an eliminative set in $G$ can be represented by a set in $G'$ containing at most one node from each pair.  
	The cost of each node in $G'$ is equal to the cost of the original node in $G$.
	\begin{align*}
		c'(v')&=c(v) \text{ for any $v\in S\cup T$} \\
		c'(v^b)&=c(v) \text{ for any $v\in B$}
	\end{align*}
	Hence, the nodes and matching of $G'$ are the following. 
	\begin{align*}
		S'&=\{v' \mid v\in S\}\cup \{v^b \mid v\in S \cap B\} \\
		T'&=\{u' \mid u\in T\} \cup \{u^b \mid u\in T\cap B\} \\
		M'&=\{u'v' \mid uv\in M\}
	\end{align*}
	The following notations for specific sets of nodes in $S'\cup T'$ will be useful. 
	\begin{align*}
		B'_S&=\{v^b \mid v\in  S \cap B\} \\
		B'_T&=\{v^b \mid v\in T\cap B\}  \\
		U'_S&=\{v' \mid v\in S \cap U\} \\
		U'_T&=\{v' \mid v\in T \cap U\}
	\end{align*}
	We will call $B'_S\cup B'_T$ the blocking nodes of $G'$.
	The non-matching edges in $G'$ are linked to one, both or none of their endpoints, and they are defined as follows. Recall that the purpose of linking is to sign those endpoint(s) that can eliminate the edge from $G_M$ by the change of preferences. 
	\begin{itemize}
		\item For any zero edge $uv\in E$:
		\begin{itemize}
			\item Edge $u'v'$ is linked to $v'$ if $u, v\in V(M)$ and $uv$ is linked to $v$.
			\item Edge $u'v'$ is linked to none of its endpoints if $v\in U$.
		\end{itemize}
		\item For any blocking edge $uv\in E$:
		\begin{itemize}
			\item Two parallel edges $u'v'$, one is linked to $v'$ and the other $u'v'$ is linked to $u'$ and edges $u'v^b$ and $u^bv'$ linked to both endpoints if $u, v\in V(M)$.
			\item Edge $u'v'$ is linked to $v'$, edge $u'v'$ linked to none of its endpoints and edge $u'v^b$ linked to $v^b$ if $u\in U$.
		\end{itemize}
	\end{itemize} 
	
	In summary, the non-matching edges of $G'$ are the following. (Linkings are indicated by underlines.)
	\begin{equation*}
		\begin{split}
			E'=&\{u'\underline{v'} \mid u, v\in V(M) \text{ and $u\underline{v}\in E$ is a zero edge}\}
			\cup \\
			&\{u'v' \mid v\in U \text{ and $uv\in E$ is a zero edge}\} 
			\cup \\ 
			&\{u'\underline{v'}, \underline{u'}v', \underline{u'v^b}, \underline{u^bv'} \mid u, v\in V(M) \text{ and $\underline{uv}\in E$ is a blocking edge}\}
			\cup \\
			&\{u'\underline{v'}, u'v', u'\underline{v^b} \mid u\in U \text{ and $u\underline{v}\in E$ is a blocking edge}\}
		\end{split}
	\end{equation*}
	
	Now we discuss how the popularity of $M$ can be captured in $G'$. 
	
	Due to the construction of $G'$ and the fact that there is no alternating path connecting two unmatched nodes in $G$, we have the following observation. 
	\begin{obs}\label{obs:no_alternating_between_two_non_blocking_in_XSXT}
		Because of the maximality of $M$, there is no alternating path from $U'_S$ to $U'_T$.
	\end{obs}
	
	Let $X'_S$ and $X'_T$ be the following sets of nodes. 
	\begin{align*}
		X'_S&=B'_S \cup U'_S \\
		X'_T&=B'_T \cup U'_T
	\end{align*}
	
	\begin{claim}\label{clm:no_blocking_inandonlyif_no alternating}
		There is a blocking structure in $G_M$ if and only if there is an alternating path in $G'$ connecting $X'_S$ and $X'_T$.
	\end{claim}
	\begin{claimproof}
		Let $R$ be a blocking structure in $G_M$. Let us suppose that $R$ is a blocking path and 
		\[R=\langle v_1, v_2, v_3 \dots v_k \rangle.\] 
		Without loss of generality, we can assume that $v_1 v_2$ is a blocking edge. 
		Then, by the construction, we have the followings. 
		\begin{align*}
			&v_1^bv'_2\in E'\text{ and }v_1^b\in X'_S\cup X'_T \\
			&v'_{2i}v'_{2i+1} \in M' \text{ and } v'_{2i+1}v'_{2i+2}\in E' \text{ for any }i\in \{1,2\dots \frac{k}{2}-1\}
		\end{align*}
		Finally, if $v_k\in U$, then $v'_k\in X_S\cup X_T$ holds. Otherwise, $v_{k-1} v_k$ is a blocking edge, thus $v'_{k-1} v^b_k\in E'$ and $v^b_k\in X'_S\cup X'_T$.
		Therefore, $\langle v^b_1, v'_2 \dots v'_k/v^b_k \rangle$ is an alternating path in $G'$. \\
		When $R$ is a blocking cycle $\langle v_1, v_2, v_3 \dots v_k, v_1 \rangle$, it can be proven similarly that there is an alternating path $\langle v_k^b, v'_1, v'_2 \dots \allowbreak v'_k, \allowbreak v_{1}^b \rangle$ in $G'$ connecting $X'_S$ and $X'_T$. 
		
		Similarly, a blocking structure in $G$ can be constructed from an alternating path $P$. By Observation \ref{obs:no_alternating_between_two_non_blocking_in_XSXT}, at least one endpoint of $P$ is part of $B'_S\cup B'_T$. Let 
		$ P = \langle v_1^b, v'_2, v'_3 \dots v'_{k}, (v^b_{k+1})\rangle, $
		where the last node $v'_{k}$ or $v^b_{k+1}$ is part of $X'_S \cup X'_T$. Let $v_1, v_2, \dots v_k, v_{k+1}$ be the equivalent nodes in $G$. If either $v_1$ or $v_{k+1}$ is equal to an internal node $v_i$, then $\langle v_1, v_2, \dots v_{i-1}\rangle$ or $\langle v_{i+1}, v_{i+2}, \dots v_{k+1} \rangle$ is a blocking cycle. Otherwise, $\langle v_1, v_2, v_3 \dots v_{k}, (v_{k+1})\rangle$ is a blocking path. 
	\end{claimproof}
	
	Note that the cost of a set $\goodset'\subseteq S'\cup T'$ is defined as the sum of the cost of the elements within the subset, \ie $c'(\goodset')$ is equal to $\sum_{v\in \goodset'}c'(v)$. For any $\goodset'\subseteq S'\cup T'$, let $G'_{\goodset'}$ be the graph that is obtained from $G'$ by deleting all non-matching edges linked to a node $v\in \goodset'$. 
	A set of nodes $\goodset'\subseteq S'\cup T'$ is called a \textbf{linked cut} if there is no alternating path from $X'_S$ to $X'_T$ in $G'_{\goodset'}$. 
	The transformed problem is to find the minimum cost linked cut in $G'$. 
	In the following, we will show that he minimum cost eliminative set in $G$ can be determined by using a minimum cost linked cut for the transformed problem. Namely, we prove the following theorem. 
	
	\begin{thm}\label{thm:opt_from_stransformed_prob}
		Let $(G, M, <, c)$ be an instance of Problem \ref{prob:inverse_bipartite_with_maxmatching}.  
		Let $\goodset'$ be a minimum cost linked cut for the transformed graph $G'$ described above.
		Then
		\begin{equation}\label{eq:opt_from_transformed_opt}
			\goodset=\{v \mid v'\in\goodset' \text{ or } v^b\in \goodset'\}
		\end{equation}
		is a minimum cost eliminative set of nodes in $G$.
	\end{thm}
	
	\begin{proof}
		
		First, let us show the following. 
		
		\begin{claim}\label{clm:eliminative_from_agoodset}
			Let $\goodset'$ be a linked cut in $G'$. Then the set in \eqref{eq:opt_from_transformed_opt}
			is an eliminative set of nodes in $G$.
		\end{claim}
		\begin{claimproof}
			Let us suppose, to the contrary, that $\goodset$ is not eliminative. Then, by Theorem \ref{thm:popularity_characterization}, there exists a blocking structure $R$ in $G^\goodset_M$, and let us assume that it is a blocking path. (The case when $R$ is a blocking cycle can be finished similarly.) If the path contains only one edge, then it is a blocking edge $uv$ connecting to an unmatched node $u\in U$. Then there is a non-matching edge between $v^b$ and $u'$, which is an alternating path connecting $X'_S$ and $X'_T$. 
			Thus, let 
			\[R= \langle v_1, v_2, \dots v_k, (v_{k+1}) \rangle,\] where either $v_k$ is an unmatched node or $v_k v_{k+1}$ is a blocking edge. Since $v_1 v_2$ is a blocking edge in $G^\goodset_M$, we get $v_1, v_2\notin \goodset$. Thus, we have
			\[v^b_1, v'_2 \notin \goodset' \text{ and } v_1^bv'_2\in E'(G'_{\goodset'}).\]
			By the construction, we have 
			\[v'_{2i}v'_{2i+1}\in M' \text{ for any } i\in \{1,2\dots \left\lfloor\frac{k}{2}\right\rfloor-1\}.\]
			Since $v_{2i+1}v_{2i+2}$ is a non-matching edge in $G^\goodset_M$, we get 
			\[v'_{2i+1}v'_{2i+2} \in E'(G'_{\goodset'}) \text{ for any } i\in \{1,2\dots \left\lfloor\frac{k}{2}\right\rfloor-1\}.\] 
			Finally, if $v_k\in U$, then $v'_{k-1} v'_{k}$ is a non-matching edge in $G'_{\goodset'}$ as it is linked to none of its endpoints. Otherwise,  $v_{k} v_{k+1}$ is a blocking edge, and it can be obtained that $v'_{k} v_{k+1}^b\in  E'(G'_{\goodset'})$, similarly to edge $v^b_1v'_2$. Therefore, $\langle v_1^b, v'_2, v'_3 \dots v'_k, (v^b_{k+1})\rangle$ is an alternating path in $G'_{\goodset'}$ connecting $X'_S$ and $X'_T$, which contradicts the condition of $\goodset'$ being a linked cut. 
		\end{claimproof}
		
		As a consequence of Claim \ref{clm:eliminative_from_agoodset}, every linked cut in $G'$ corresponds to an eliminative set in $G$ of at most the same cost. To finish the proof of Theorem \ref{thm:opt_from_stransformed_prob}, we will demonstrate that, for every eliminative set of nodes in $G$, a linked cut of equal cost can be constructed in $G'$. Namely, we prove the following statement. 
		
		For any $\goodset_1\subseteq V, \goodset_2\subseteq B$, let us define the following set of nodes in $G'$.
		\begin{equation}\label{eq:goodset_from_eliminative_and_K1K2}
			\goodset'(\goodset_1, \goodset_2)=\{v'\mid v\in \goodset_1\} \cup \{v^b \mid v\in \goodset_2\}
		\end{equation}
		
		\begin{claim}\label{clm:removingonelement_from_a_linkedcut}
			Let $\goodset_1\subseteq V, \goodset_2\subseteq B$, such that $K_0=\goodset'(\goodset_1, \goodset_2)$ is a linked cut. If $v\in \goodset_1 \cap \goodset_2$, then either $\goodset'(\goodset_1\setminus\{v\}, \goodset_2)$ or $\goodset'(\goodset_1, \goodset_2\setminus\{v\})$ is also a linked cut in $G'$. 
		\end{claim}
		\begin{claimproof}
			Suppose to the contrary that neither of $\goodset_0\setminus\{v'\}$ nor $\goodset_0\setminus\{v^b\}$ is a linked cut. 
			
			On one hand, as $\goodset_0\setminus\{v'\}$ is not a linked cut, there is an alternating path $P'$ from $X'_S$ to $X'_T$ in $G'_{\goodset_0\setminus\{v'\}}$.  Since $\goodset_0$ is a linked cut, $P'$ is not part of $G'_{\goodset_0}$. Thus, there is an edge $v'_{-1}v'\in P'$ linked to $v'$ and it is not linked to any other node in $\goodset_0\setminus\{v'\}$. Let $P'_{rv'}$ denote the part of $P'$ that starts with $v'$ and a matching edge. This is an alternating path starting at $v'$ and ending at $r\in X'_S\cup X'_T$. Since any edge in $P'-v'_{-1}v'$ is part of $G'_{\goodset_0}$, we have $P'_{rv'}\subseteq G'_{\goodset_0}$. 
			
			On the other hand, there is an alternating path $P'$ from $X'_S$ to $X'_T$ in $G'_{\goodset_0\setminus\{v^b\}}$ that is not part of $G'_{\goodset_0}$. Therefore, it starts at $v^b$ and let $v^b w'$ be the first edge in $P'$. Thus, we have
			\begin{equation}\label{eq:w'v'_is_part_of_G'K0}
				w'\notin\goodset_0 \text{ and } vw \text{ is a blocking edge in } G.
			\end{equation}
			Let $P_{w'z}$ denote the path that we obtain from $P'$ by deleting $v^b$. This is an alternating path from $w'$ that starts with a matched edge and ends in $z\in X'_S\cup X'_T$. 
			Since any edge in $P-v^b w'$ is part of $G'_{\goodset_0}$, we get that $P_{w'z}\subseteq G'_{\goodset_0}$. 
			
			Finally, by \eqref{eq:w'v'_is_part_of_G'K0}, there is a non-matching edge $v'w'$ part of $G'_{\goodset_0}$. 
			In conclusion, every edge in $P_{rv'}+ v'w'+ P_{w'z}$ is part of $G'_{\goodset_0}$. Therefore, the walk obtained by combining $P_{rv'}, v'w', P_{w'z}$ is an alternating walk connecting $X'_S$ and $X'_T$. Since $G'$ is bipartite, it contains an alternating path from $X'_S$ to $X'_T$. This is a contradiction, as $\goodset_0$ was a good selection.
		\end{claimproof}
		
		\begin{claim}\label{clm:good_from_eliminative}
			Let $\goodset$ be an eliminative set in $G$. The set $\goodset$ can be partitioned  into two sets $\goodset_1\cup \goodset_2=\goodset$, $\goodset_1\cap \goodset_2=\emptyset$, $\goodset_2\subseteq B$, such that 
			\begin{equation*}
				\goodset'(\goodset_1, \goodset_2)
			\end{equation*}
			is a linked cut in $G'$.
		\end{claim}
		\begin{claimproof}
			First, let us define the following set of nodes 
			$\goodset''= \goodset'(\goodset, \goodset\cap B)$.
				First, we will show that 
				$\goodset''$ is a linked cut in $G'$. 
				Suppose to the contrary that there exists an alternating path $P'$ from $X'_S$ to $X'_T$ in $G'_{\goodset''}$. According to Observation \ref{obs:no_alternating_between_two_non_blocking_in_XSXT}, at least one endpoint is part of  $B'_S\cup B'_T$. Let us suppose that 
				\[P=\langle v^b_1, v'_2, v'_3 \dots v'_k \rangle,\] where $v_1\in B'_S$ and $v_k\in U'_T$. (When $P'$ is connecting $B'_S$ and $B'_T$, the proof can be finished similarly.)
				Since $v^b_1 v'_2$ is a non-matching edge in $G'_{\goodset''}$ linked to both endpoints, edge $v_1 v_2$ is originally a blocking edge in $G$ and
				\[v^b_1, v'_2\notin \goodset''.\]
				Thus, $v_1, v_2\notin \goodset$ and  $v_1 v_2$ remains blocking in $G^\goodset_M$.
				Similarly, we get 
				\[v_{2i}v_{2i+1} \in M \text{ and } v_{2i+1}v_{2i+2}\in E(G^\goodset_M)\setminus M\]
				for any $i\in \{1,2\dots \frac{k}{2}-1\}$. 
				If there is an index $i\in\{2,3\dots k-1\}$, such that $v'_i=v'_1$, then $\langle v_{1}, v_2 \dots v_{i-1}, v_i=v_1 \rangle$ is a blocking cycle. (Note that $v_i\neq v_j$, if $i\neq j$ and $i,j\notin \{1, k\}$, since $v'_i, v'_j\in (S'\cup T')\setminus(X'_S\cup X'_T)$ and there is a bijection between $(S'\cup T')\setminus(X'_S\cup X'_T)$ and $S\cup T\setminus U$.)
				Finally, as $v_k\in U$, the path of $\langle v_1, v_2 \dots v_k\rangle$ is a blocking path in $G^\goodset_M$. This contradicts to the condition that $\goodset$ is an eliminative set. 
			In summary, we got that 
			\begin{equation*}
				\goodset'(\goodset, \goodset\cap B)=\goodset''
			\end{equation*}
			is a linked cut in $G'$.
			By Claim \ref{clm:removingonelement_from_a_linkedcut}, 
			we can divide $\goodset$ into two sets by removing either $v'$ or $v^b$  from $\goodset''$ one at a time for any blocking node $v\in \goodset$.
			This finishes the proof of the claim.
		\end{claimproof}
		
		Due to Claims \ref{clm:eliminative_from_agoodset} and \ref{clm:good_from_eliminative}, the cost of a minimal eliminative set in $G$ is equal to the cost of a minimal linked cut in $G'$, and these solutions are equivalent. This finishes the proof of Theorem \ref{thm:opt_from_stransformed_prob}.
	\end{proof}
	
	To sum up everything, finding a minimum cost linked cut in the transformed problem is sufficient to solve Problem \ref{prob:inverse_bipartite_with_maxmatching}. The following section will discuss an algorithm for this purpose.

	\subsection{Algorithm for computing a minimum linked cut in $G'$} \label{subsec:alg_for_max}
	In this section, an auxiliary network graph $G^*$ with terminal nodes $s, t$ will be defined, and we will show that the minimum $s$-$t$ cut of this graph is equivalent to a minimum linked cut in $G'$.
	The idea of the following model is to create a graph in which deleting an arc corresponds to a node being part of a linked cut. 
	
	Let us start by defining this auxiliary graph $G^*$ for the transformed problem $(G', M', c')$. 
	Every node $v'$ or $v^b$ from $(S'\cup T')\setminus(U'_S\cup U'_T)$ is duplicated as $v$ or $v_b$. Two extra nodes, $n_S$ and $n_T$, are created to represent $U'_S$ and $U'_T$, respectively.
	A new node $m_{uv}$ is created for every matching edge $u'v'\in M'$. We call these nodes the matching nodes. 
	Finally, let us define two terminal nodes $s, t$. In summary, the nodes of $G^*$ are the following. 
	\begin{equation*}
		V(G^*)=\{v \mid v'\in V(M')\} \cup \{v_b \mid v^b \in B'_S\cup B'_T\} \cup \{m_{uv} \mid u'v'\in M' \} \cup \{n_S, n_T, s, t\}
	\end{equation*}
	
\begin{figure}
		\centering
			\begin{tikzpicture}[scale=1.2, transform shape,  main/.style = {draw, circle}, pil/.style={->, thick, shorten <=2pt, shorten >=2pt}]
				\node[main] (s) {$s$}; 
				\node[main, \blockingcolor, thick] (bu2)  [above right of=s, above right=2mm] {\tiny$u_{2b}$}; 
				\node[main] (v2) [right of=bu2, right=2mm] {$v_2$}; 
				\node[main, \blockingcolor, , thick] (v1) [above of=v2, above=2mm] {$v_1$}; 
				\node[main] (v3) [below of=v2, below=4mm] {$v_3$}; 
				\node[main, \matchingcolor] (m1) [right of=v1, right=2mm] {\tiny $m_{11}$};
				\node[main, \matchingcolor] (m2) [right of=v2, right=2mm] {\tiny $m_{22}$};
				\node[main, \matchingcolor] (m3) [right of=v3, right=2mm] {\tiny $m_{33}$};
				\node[main] (u1) [right of=m1, right=2mm] {$u_1$}; 
				\node[main, \blockingcolor, , thick] (u2) [right of=m2, right=2mm] {$u_2$}; 
				\node[main] (u3) [right of=m3, right=2mm] {$u_3$};
				\node[main, scale= 0.85] (nT) [below of=bu2, below=14mm] {$n_T$}; 
				\node[main, \blockingcolor, , thick] (bv1)  [right of=u2, right= 2mm] {\tiny$v_{1b}$};
				\node[main] (t) [below right of=bv1, below right=2mm] {$t$}; 
				
				\draw[pil] (s) -> node[above left] {\tiny$c'(u^b_2)$} (bu2) ;
				\draw[pil] (bu2) -> (v1);
				\draw[pil] (s) -> (nT);
				\draw[pil] (v1) -> node[above] {\tiny$c'(v'_1)$} (m1);
				\draw[pil] (v2) -> node[above] {\tiny$c'(v'_2)$} (m2);
				\draw[pil] (v3) -> node[above] {\tiny$c'(v'_3)$} (m3);
				\draw[pil] (m1) -> node[above] {\tiny$c'(u'_1)$} (u1);
				\draw[pil] (m2) -> node[above] {\tiny$c'(u'_2)$} (u2);
				\draw[pil] (m3) -> node[above] {\tiny$c'(u'_3)$} (u3);
				\draw[pil] (u2) -> (bv1);
				\draw[pil] (bv1) -> node[above right] {\tiny$c'(v^b_1)$} (t);
				\draw[pil] (m2) -> (v1);
				\draw[pil] (m3) -> (v2);
				\draw[pil] (u1) -> (m2);
				\draw[pil] (u2) -> (m1);
				\draw[pil] (nT) edge[bend right] (m3);
			\end{tikzpicture} 	
		\caption{The corresponding auxiliary graph for the transformed problem shown in Fig. \ref{fig:auxgraph_transformed_prob}. The blocking nodes are \blockingcolor, while the matching nodes are \matchingcolor. The unlabelled arcs have infinite capacities.}
		\label{fig:auxgraph_mincut_model}
	\end{figure}
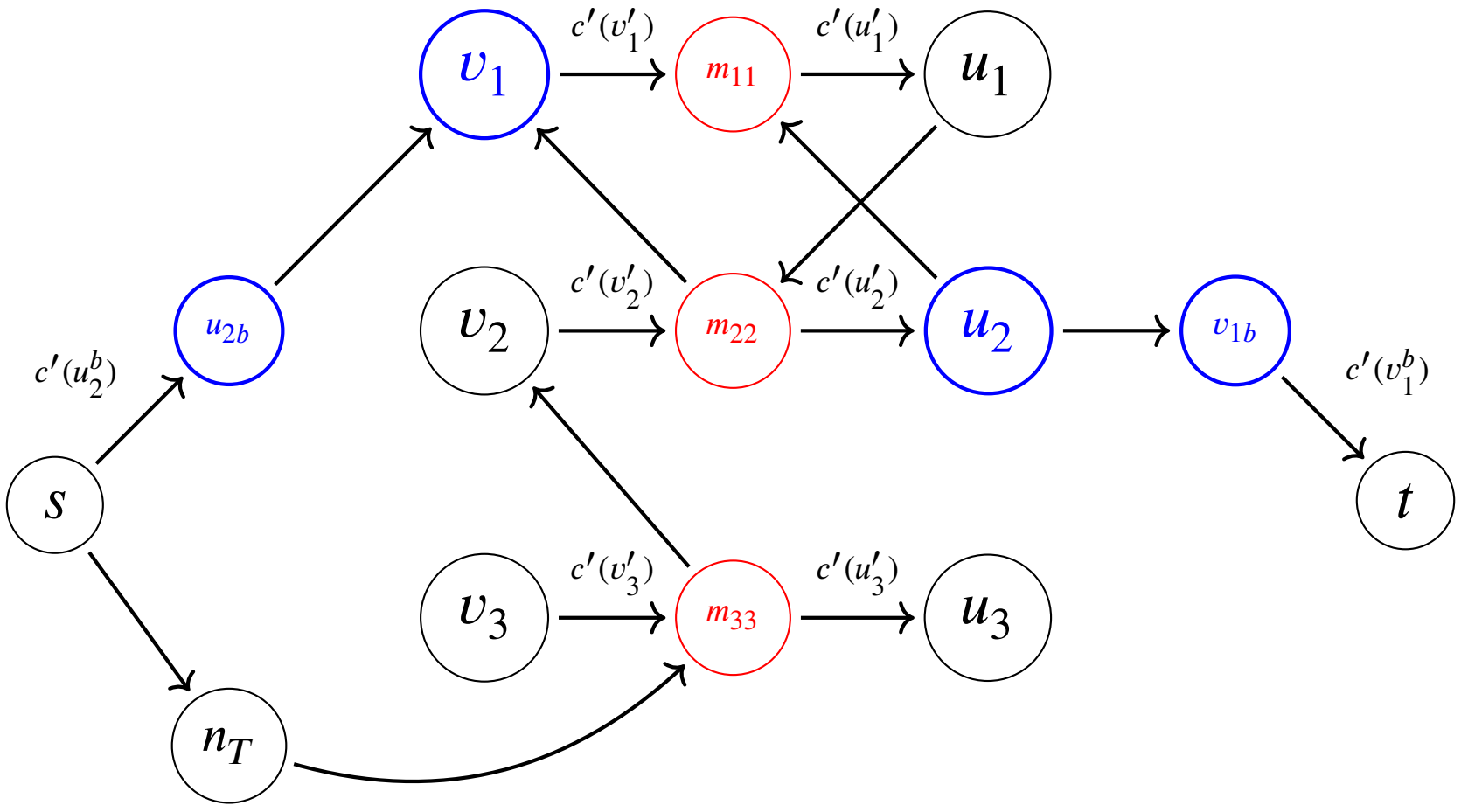

	For the sake of simplicity, $\overline{X'_S}$ and $\overline{X'_T}$ denote the sets $S'\setminus X'_S$ and $T'\setminus X'_T$, respectively. Then the following arcs are given to $G^*$. (See Fig. \ref{fig:auxgraph_mincut_model}.)
	\begin{itemize}
		\item For any $u'v' \in M'$, where $v'\in S'$ and  $u'\in T'$, arcs $v \rightarrow m_{uv}$ and $m_{uv} \rightarrow u$ with capacities $c^*(vm_{uv})=c'(v)$ and $c^*(m_{uv}u)=c'(u)$, respectively.
		\item For any non-matching edge $u'v'$: 
		\begin{itemize}
			\item Arc $m_{uM(u)} \rightarrow v$ with capacity $\infty$, if $v'\in \overline{X'_S}, u'\in \overline{X'_T}$ and $u'v'$ is linked to $v'$. 
			\item Arc $u \rightarrow m_{M(v)v}$ with capacity $\infty$, if $v'\in \overline{X'_S}, u'\in \overline{X'_T}$ and $u'v'$ is linked to $u'$.
			\item Arc $n_T \rightarrow m_{M(v)v}$ with capacity $\infty$, if $u'\in U'_T$. 
			\item Arc $m_{uM(u)} \rightarrow n_S$ with capacity $\infty$, if $v'\in U'_S$.
		\end{itemize} 
		\item For any non-matching edge $u^bv'$: 
		\begin{itemize}
			\item Arc $u_b \rightarrow v$ with capacity $\infty$, if $v'\in \overline{X'_S}$ and $u^b\in B'_T$.
			\item Arc $v \rightarrow u_b$ with capacity $\infty$, if $v'\in \overline{X'_T}$ and $u^b\in B'_S$.
			\item Arc $u_b \rightarrow n_S$ with capacity $\infty$, if $v'\in U'_T$ and $u^b\in B'_S$.
			\item Arc $n_T \rightarrow u_b$ with capacity $\infty$, if $v'\in U'_S$ and $u^b\in B'_T$.
		\end{itemize}
		
		\item For any blocking node $u^b\in B'_T$ and $v^b\in B'_S$, arcs $s \rightarrow u_b$ and $v_b \rightarrow t$ with capacities $c^*(su_b)=c'(u^b)$ and $c^*(v_b t)=c'(v^b)$, respectively.
		\item Arcs $s \rightarrow n_T$ and $n_S \rightarrow t$ with capacity $\infty$.
	\end{itemize}
	
		We will prove that computing the minimum cut in $G^*$ defines a minimum cost linked cut in $G'$.
		The aim is to show that deleting arc $v \rightarrow m_{uv}$ or $m_{uv} \rightarrow u$ is equivalent to adding $v'$ or $u'$ to $\goodset'$, while removing the arc $s \rightarrow v_b$ or $v_b \rightarrow t$ is equal to including $v^b$ or $u^b$.
		
		For this, a corresponding set is defined for any finite cut in $G^*$.
		Note that $\{su_b \mid u^b\in B'_T\} \cup \{v_bt \mid v^b\in B'_S \}$ is a finite cut in $G^*$ as there is no alternating path between $U'_S$ and $U'_T$ in $G'$.
		Let $\cut$ be an arbitrary finite cut in $G^*$, and $\goodset'(\cut)\subset V'$ is defined the following way.
		\begin{itemize} 
			\item $v'\in \goodset' (\cut)$, if $v'\in S'$ and $v \rightarrow m_{uv}\in \cut$
			\item $u'\in \goodset' (\cut)$, if $u'\in T'$ and $m_{uv} \rightarrow u\in \cut$
			\item $v^b\in  \goodset' (\cut)$, if $v^b\in X'_S$ is a blocking node and $v_b \rightarrow t\in \cut$
			\item $u^b\in  \goodset' (\cut)$, if $u^b\in X'_T$ is a blocking node and $s \rightarrow u_b\in \cut$
		\end{itemize}
		Similarly, we can define a cut $\cut(\goodset')$ corresponding to a set of nodes $\goodset$ in $G'$.
		
		Note that any minimum $s$-$t$ cut in $G^*$ only contains arcs with finite capacities. Thus, if $\cut$ is a minimum $s$-$t$ cut, then the capacity of this cut is equal to $\sum_{w\in \goodset' (\cut)}c'(w)$.
		\begin{lem} \label{lem:min_cut=min_good_set}
			Let $\cut\in E(G^*)$ be a minimum $s$-$t$ cut in $G^*$ and $\goodset'$ a minimum cost linked cut in $G'$.  Then 
			\begin{equation*}
				\displaystyle \sum_{e\in \cut}c^*(e) = \sum_{w\in \goodset'}c'(w).
			\end{equation*}
		\end{lem}
		
		\begin{proof}
			First, we will show that $\sum_{e\in \cut}c^*(e) \geq \sum_{w\in \goodset'}c'(w)$, and then the other direction will be proven. 
			\\
			$\boldsymbol{\displaystyle \sum_{e\in \cut}c^*(e) \geq \sum_{w\in \goodset'}c'(w)}:$
			
			Let $\goodset'(\cut)$ be defined as above.
			Arguing indirectly, assume there is an alternating path $P'$ from $X'_S$ to $X'_T$ in $G'_{\goodset'(\cut)}$. 
			First, let us consider the case when $P'$ has only one edge, meaning there is an edge between $v^b\in B'_S\cup B'_T$ and $u'\in U'_S\cup U'_T$. Since $v^bu'$ is part of $G'_{\goodset'(\cut)}$, we have $v^b\notin \goodset'(\cut)$. Therefore, $b_v\rightarrow t\notin \cut$ and the path of $s\rightarrow n_T\rightarrow b_v\rightarrow t$ is part of $G^*-\cut$. This is a contradiction. 
			
			Now, let us discuss the case when $P'$ has more than one edge. 
			First, let us suppose that it is connecting $B'_S\cup B'_T$ and $U'_S\cup U'_T$. Without loss of generality, we assume that its endpoints are $u_1^b\in B'_T$ and $v'_k\in U'_S$ and 
			\[P'=  u^b_1, v'_1, u'_2, v'_2 \dots u'_k, v'_k.\]
			As $u_1^b v'_1 \in G'_{\goodset'(\cut)}$, we have that $u^b_1$ and $v'_1$ are not a part of $\goodset'(\cut)$. This is equivalent to $s \rightarrow {u_1}_b \notin F$ and $v_1 \rightarrow m_{u_2v_1} \notin \cut$. This means that 
			\[s \rightarrow {u_1}_b \rightarrow v_1 \rightarrow m_{u_2v_1}\subseteq G^*-\cut.\]
			Since $u'_2v'_2\in G'_{\goodset'(\cut)}$, it is linked to an endpoint that is not a part of $\goodset'(\cut)$. If it is still linked to $u'_2$, then $u'_2\notin \goodset'(\cut)$ and $m_{u_2v_1} \rightarrow u_2 \notin \cut$. Thus, $m_{u_2v_1} \rightarrow u_2 \rightarrow  m_{u_3v_2}$ is a path in $G^*-\cut$. 
			Otherwise, the edge $u'_2v'_2$ is linked to $v'_2$ and $m_{u_2v_1} \rightarrow v_2 \rightarrow  m_{u_3v_2}$  is a path from $m_{u_2v_1}$ to $m_{u_3v_2}$ in $G^*-F$. \\
			By repeating this argument, we obtain that
			\[m_{u_{i}v_{i-1}} \rightarrow u_{i} \rightarrow m_{u_{i+1}v_{i}}\subseteq G^*-F \quad \text{ or } \quad m_{u_{i}v_{i-1}} \rightarrow v_{i} \rightarrow m_{u_{i+1}v_{i}}\subseteq G^*-F\] 
			holds for any $i\in \{2, 3 \dots k\}$. Finally, as $u'_k v'_k$ is a non-matching edge in $G'$ and $v'_k \in U'_S$, there is an arc $m_{u_kv_{k-1}} \rightarrow n_S$ in the auxiliary graph $G^*$. Thus, 
			\[m_{u_kv_{k-1}} \rightarrow n_S \rightarrow t\] 
			is clearly part of $G^*-\cut$, as its arcs have infinite capacities. 
			Therefore, there is an $st$-path in $G^*-\cut$, which is a contradiction. 
			
			When the endpoints of $P'$ are blocking nodes $v_1^b, v_k^b\in B'_S \cup B'_T$, the proof can be finished similarly.
			
			Thus, $\goodset'(\cut)$ is a linked cut and 
			\begin{equation*}
				\displaystyle \sum_{e\in \cut}c^*(e) =\sum_{w\in \goodset'(\cut)}c'(w)\geq \sum_{w\in \goodset'}c'(w)
			\end{equation*}
			This finishes the first part of the proof. 
			\\
			$\boldsymbol{\displaystyle \sum_{e\in \cut}c^*(e) \leq \sum_{w\in \goodset'}c'(w)}:$
			Let $\cut(\goodset')$ be a set of arcs defined above. Let us suppose to the contrary that there is an $st$-path $P$ in $G^*-\cut(\goodset')$. 
			In cases where there is no matching node $P$, the path will take the form of $s\rightarrow n_T\rightarrow b_v\rightarrow t$ or  $s\rightarrow u_b\rightarrow n_S \rightarrow t$. We will discuss the case when the remaining path is $s\rightarrow n_T\rightarrow b_v\rightarrow t$, and the other case can be managed similarly. Since $b_v\rightarrow t \notin \cut(\goodset')$, then $v^b \notin \goodset'$ holds. As $n_T \rightarrow b_v\in E(G^*)$, there is a non-matching edge $u'v^b$ linked to $v^b$ in $G'_{\goodset}$, where $u'\in U'_T$ and $v^b\in B'_S$. Thus, this edge is an alternating path from $X'_S$ to $X'_T$, which contradicts the requirement for $\goodset'$ to be a good set.
			
			When there are matching nodes in $P$, let us denote the matching nodes of this path by $m_{u_2v_1}, m_{u_3v_2}, \dots m_{u_kv_{k-1}}$ in the same order as they appear in the path. 
			The first part of $P$ is either $s\rightarrow u_b \rightarrow v_1 \rightarrow m_{u_2v_1}$ or $s \rightarrow n_T \rightarrow m_{u_2v_1}$. 
			In the first case, there is a non-matching edge $u^b v'_1$ in $G'$ by the construction. 
			Since $s\rightarrow u_b, v_1\rightarrow m_{u_1v_1} \notin \cut(\goodset')$, then $u^b, v'_1 \notin \goodset'$ and $u^b v_1\in E'( G'_{\goodset'})$. In the second case, there is a non-matching edge $u' v'_1\in E'(G')$ by the construction. Since $u'\in U'_T$, the edge $u' v'_1$ is linked to none of its endpoints and it is part of $G'_{\goodset'}$. Therefore, we get that
			\[u^b v_1\in E'( G'_{\goodset'}) \quad \text{ or } \quad u' v_1\in E'( G'_{\goodset'}),\]
			where $u^b\in B'_T$ or $u'\in U'_T$.
			It is straightforward that
			\[v'_iu'_{i+1}\in M' \] 
			holds for any $i\in \{1, 2, \dots k\}$.
			Then, the directed path from $m_{u_iv_{i-1}}$ to $m_{u_{i+1}v_i}$ represents a non-matching $u'_iv'_i$ in $G'$. By the construction, this part of the path is either $m_{u_2v_1}\rightarrow u_2 \rightarrow m_{u_3v_2}$ or $m_{u_2v_1} \rightarrow v_2 \rightarrow m_{u_3v_2}$. If it contains $u_2$, then $m_{u_2v_1} \rightarrow u_2\notin \cut$ and $u'_2 \notin \goodset'$. Otherwise,  $v_2 \rightarrow m_{u_3v_2} \notin \cut$ and $v'_2 \notin \goodset'$. In both cases, we get that $u'_2v'_2$ is part of the $G'_{\goodset'}$. 
			Similarly, it can be obtained that 
			\[u'_iv'_i\in E'( G'_{\goodset'})\] 
			holds for any $i\in \{1, 2, \dots k-1\}$. 
			Finally, it can be established that there is a node $v'\in U'_S$ or $v^b\in B'_S$, such that
			\[u'_k v'\in E'( G'_{\goodset'}) \quad \text{ or } \quad u'_k v^b\in E'( G'_{\goodset'}),\]
			with a proof that is similar to $u'$ or $u^b$. 
			Hence, $\langle u'/u^b, v'_1, u'_2, v'_2 \dots v'_{k-1}, u'_{k}, v'/v^b \rangle$ is an alternating walk in $G'_{\goodset'}$ between $X'_S$ and $X'_T$. It contains an alternating path between $X'_S$ and $X'_T$,  which is a contradiction.
			Therefore, there is no $st$-path in $G^*-\cut(\goodset')$.
			
			Thus, $\cut(\goodset')$ is a cut in $G^*$ and 
			\begin{equation*}
				\displaystyle \sum_{e\in \cut}c^*(e) \leq 	\displaystyle \sum_{e\in \cut(\goodset')}c^*(e) = \sum_{w\in \goodset'}c'(w)
			\end{equation*}
			This finishes the proof of Lemma \ref{lem:min_cut=min_good_set}. 
		\end{proof}
	
	\begin{figure}[h]
		\raggedright
		\begin{subfigure}[b]{0.65\textwidth}
			\begin{tikzpicture}[scale=1, transform shape,  main/.style = {draw, circle}, pil/.style={->, thick, shorten <=2pt, shorten >=2pt}]
				\node[main] (s) {$s$}; 
				\node[main, \blockingcolor] (bu2)  [above right of=s, above right=2mm] {\tiny$u_{2b}$}; 
				\node[main] (v2) [right of=bu2, right=2mm] {$v_2$}; 
				\node[main, \blockingcolor] (v1) [above of=v2, above=2mm] {$v_1$}; 
				\node[main] (v3) [below of=v2, below=4mm] {$v_3$}; 
				\node[main, \matchingcolor] (m1) [right of=v1, right=2mm] {\tiny $m_{11}$};
				\node[main, \matchingcolor] (m2) [right of=v2, right=2mm] {\tiny $m_{22}$};
				\node[main, \matchingcolor] (m3) [right of=v3, right=2mm] {\tiny $m_{33}$};
				\node[main] (u1) [right of=m1, right=2mm] {$u_1$}; 
				\node[main, \blockingcolor] (u2) [right of=m2, right=2mm] {$u_2$}; 
				\node[main] (u3) [right of=m3, right=2mm] {$u_3$};
				\node[main, scale= 0.85] (nT) [below of=bu2, below=14mm] {$n_T$}; 
				\node[main, \blockingcolor] (bv1)  [right of=u2, right= 2mm] {\tiny$v_{1b}$};
				\node[main] (t) [below right of=bv1, below right=2mm] {$t$}; 
				
				\draw[pil] (s) -> node[above left] {\tiny$1$} (bu2) ;
				\draw[pil] (bu2) -> (v1);
				\draw[pil] (s) -> (nT);
				\draw[pil] (v1) -> node[above] {\tiny$1$} (m1);
				\draw[pil] (v2) -> node[above] {\tiny$1$} (m2);
				\draw[pil] (v3) -> node[above] {\tiny$1$} (m3);
				\draw[pil] (m1) -> node[above] {\tiny$1$} (u1);
				\draw[pil] (m2) -> node[above] {\tiny$1$} (u2);
				\draw[pil] (m3) -> node[above] {\tiny$1$} (u3);
				\draw[pil] (u2) -> (bv1);
				\draw[pil, thick, black!50!yellow, \thickedge] (bv1) -> node[above right] {\tiny$1$} (t);
				\draw[pil] (m2) -> (v1);
				\draw[pil] (m3) -> (v2);
				\draw[pil] (u1) -> (m2);
				\draw[pil] (u2) -> (m1);
				\draw[pil] (nT) edge[bend right] (m3);
			\end{tikzpicture} 	
			\vspace{1cm}
			\begin{tikzpicture}[scale=1.1, transform shape,  main/.style = {draw, circle}, pil/.style={-{Circle[]}, thick, shorten <=2pt, shorten >=2pt}]
				\node[main] (v1) {$v_1$}; 
				\node[main, black!50!green,  thick] (bv1)  [right of=v1, right=2mm]  {\tiny$v^b_{1}$};
				\node[main] (v2)[right of=bv1, right=2mm] {$v_2$};  
				\node[main] (u1) [below of=v1, below=2mm] {$u_1$}; 
				\node[main, line width=2pt, black!50!yellow] (u2) [below of=v2, below=2mm] {$u_2$}; 
				\node[main, black!50!green,  thick] (bu2)  [right of=u2, right= 2mm] {\tiny$u^b_{2}$};
				\node[main] (u3) [right of=bu2, right=2mm] {$u_3$};
				\node[main, black!50!green,  thick] (u4) [right of=u3, right=2mm] {$u_4$};
				\node[main] (v3) [above of=u3, above=2mm] {$v_3$}; 
				
				\draw[\matchingcolor, \thickedge] (v1) -- (u1) ;
				\draw[\matchingcolor, \thickedge] (v2) -- (u2);
				\draw[\matchingcolor, \thickedge] (v3) -- (u3);
				\draw[pil] (v2) -> (u1);
				\draw[pil] (u3) -> (v2);
				\draw[thick, shorten <=2pt, shorten >=2pt] (v3) -- (u4);
				\draw[-{Circle[scale=0.7]}, \thickedge, black!50!yellow] (v1)  edge[bend right=10]  (u2);
				\draw[pil] (u2)  edge[bend left=30] (v1);
				\draw[{Circle[scale=0.7]}-{Circle[scale=0.7]}, \thickedge, black!50!yellow, shorten <=2pt, shorten >=2pt] (bv1) -- (u2);
				\draw[{Circle[]}-{Circle[]}, thick, shorten <=2pt, shorten >=2pt] (v1) -- (bu2);
			\end{tikzpicture} 	
		\end{subfigure}
		\begin{subfigure}[b]{0.25\textwidth}
			\begin{subfigure}[b]{1\textwidth}
				\begin{tikzpicture}[scale=0.9, transform shape,  main/.style = {draw, circle}]
					\begin{scope}
						\node[main] (1) {$v_1$}; 
						\node[main] (2) [right of=1, right=4mm] {$v_2$}; 
						\node[main] (3) [right of=2, right=4mm] {$v_3$}; 
						\node[main] (4) [below of=1, below=7mm] {$u_1$}; 
						\node[main, black!50!yellow,  line width=2pt] (5) [right of=4, right=4mm] {$u_2$}; 
						\node[main] (6) [right of=5, right=4mm] {$u_3$};
						\node[main] (7) [right of=6, right=4mm] {$u_4$};
						
						\draw[\matchingcolor, \thickedge] (1) -- (4)  node[near end, fill=white, scale=0.6] {2} 
						node[near start, fill=white, scale=0.6] {2};
						\draw[\matchingcolor, \thickedge] (2) -- (5) node[near start, fill=white, scale=0.6] {2} node[near end, fill=white, scale=0.6] {2};
						\draw[\matchingcolor, \thickedge] (3) -- (6) 	node[near start, fill=white, scale=0.6] {1} node[near end, fill=white, scale=0.6] {1};
						\draw[\blockingcolor, dotted, \thickedge] (1) -- (5) 	node[near start, fill=white, scale=0.6] {1} node[near end, fill=white, scale=0.6] {1};
						\draw[\zerocolor] (2) -- (4) 	node[near start, fill=white, scale=0.6] {3} node[near end, fill=white, scale=0.6] {1};
						\draw[\zerocolor] (2) -- (6) 	node[near start, fill=white, scale=0.6] {1} node[near end, fill=white, scale=0.6] {2};
						\draw[\zerocolor] (3) -- (7) 	node[near start, fill=white, scale=0.6] {2} node[near end, fill=white, scale=0.6] {1};
					\end{scope}
				\end{tikzpicture}
			\end{subfigure}\vspace{1cm}
			\begin{subfigure}[b]{1\textwidth}
				\begin{tikzpicture}[scale=0.9, transform shape,  main/.style = {draw, circle}]
					\begin{scope}
						\node[main] (1) {$v_1$}; 
						\node[main] (2) [right of=1, right=4mm] {$v_2$}; 
						\node[main] (3) [right of=2, right=4mm] {$v_3$}; 
						\node[main] (4) [below of=1, below=7mm] {$u_1$}; 
						\node[main] (5) [right of=4, right=4mm] {$u_2$}; 
						\node[main] (6) [right of=5, right=4mm] {$u_3$};
						\node[main] (7) [right of=6, right=4mm] {$u_4$};
						
						\draw[\matchingcolor, \thickedge] (1) -- (4)  node[near end, fill=white, scale=0.6] {2} 
						node[near start, fill=white, scale=0.6] {2};
						\draw[\matchingcolor, \thickedge] (2) -- (5) node[near start, fill=white, scale=0.6] {2} node[near end, fill=white, scale=0.6] {1};
						\draw[\matchingcolor, \thickedge] (3) -- (6) 	node[near start, fill=white, scale=0.6] {1} node[near end, fill=white, scale=0.6] {1};
						\draw[\zerocolor] (1) -- (5) 	node[near start, fill=white, scale=0.6] {1} node[near end, fill=white, scale=0.6] {2};
						\draw[\zerocolor] (2) -- (4) 	node[near start, fill=white, scale=0.6] {3} node[near end, fill=white, scale=0.6] {1};
						\draw[\zerocolor] (2) -- (6) 	node[near start, fill=white, scale=0.6] {1} node[near end, fill=white, scale=0.6] {2};
						\draw[\zerocolor] (3) -- (7) 	node[near start, fill=white, scale=0.6] {2} node[near end, fill=white, scale=0.6] {1};
					\end{scope}
				\end{tikzpicture}
				\vspace{1cm}
			\end{subfigure}
		\end{subfigure}
		\caption{On the left, the auxiliary graph $G^*$ with cost $c \equiv 1$ and the transformed problem $G'$. The yellow arc shows a minimum $s$-$t$ cut in $G^*$, which corresponds to the yellow node in $G'$. After deleting the linked (yellow) edges from $G'$, there will be no alternating path between $X_S$ and $X_T$ (green nodes). \\
			On the right, the original problem with the original preference lists (above) and with the modified ones (below) according to the min-cut.}
		\label{fig:solution_for_the_example}
	\end{figure}
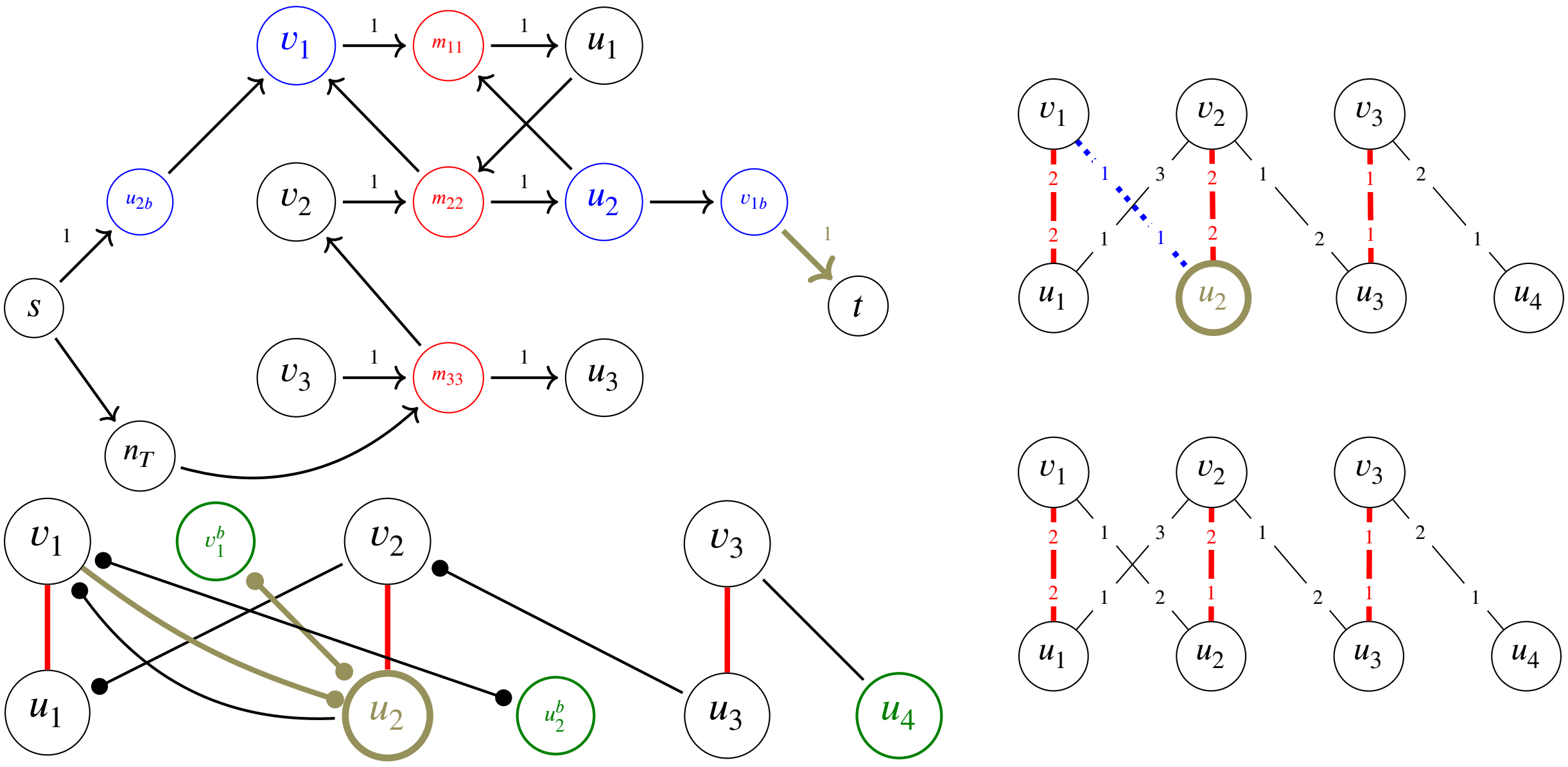

	In summary, the minimum cut in $G^*$ corresponds to a minimum-cost linked cut in $G'$. 
	According to Theorem \ref{thm:opt_from_stransformed_prob}, this linked cut is equivalent to a minimum-cost eliminative set of nodes in $G =(V, E)$. 
	Therefore, Problem \ref{prob:inverse_bipartite_with_maxmatching} with a maximum-size matching can be solved using Algorithm \ref{alg:mincost}. The running time of this algorithm is determined by step 3, which involves computing a minimum cut in the directed graph $G^*$. The complexity of this step depends on the size of $G^*$. The auxiliary graph \(G^* = (V^*, A^*)\) contains \(O(|V|)\) nodes and \(O(|V| + |E|)\) arcs. Consequently, by employing Orlin's
	\(O(|V^*||A^*|)\) max-flow algorithm \cite{orlin},  the running time of Algorithm \ref{alg:mincost} is 
	\(O(|V|^2 + |V||E|)\), which is polynomial in the size of the original problem instance.
	\begin{algorithm}[!ht]
		\begin{algorithmic}[1]
			\State{} Input: $(G, M, <, c)$ an instance of Problem \ref{prob:inverse_bipartite_with_maxmatching}
			\State{} Create the auxiliary graph $G^*$ as described above. 
			\State{} Let $\cut$ be a minimum cut of $G^*$. 
			\State{} RETURN $\goodset = \left\{v \mid  m_{uv} v\in \cut \text{ or }  v_b t\in \cut \right\} \cup \left\{u \mid  u m_{uv}\in \cut  \text{ or } s u_b\in \cut \right\}$
		\end{algorithmic}
		\caption{Minimum cost eliminative set in a bipartite graph with maximum size matching}\label{alg:mincost}
	\end{algorithm}
	
	In problem \ref{prob:inverse_bipartite_with_maxmatching}, we assume that the cost function is positive. Algorithm \ref{alg:mincost} can be used with an arbitrary cost function $c:S\cup T \rightarrow \mathbb{N}\cup \{\infty\}$ as follows. First, the preference lists are altered at every node $v$ such that $c^*(v)\leq 0$ according to Observation \ref{obs:changing_a_preference_list_means}. The obtained problem is an instance of Problem \ref{prob:inverse_bipartite_with_maxmatching}, thus, Algorithm \ref{alg:mincost} solves it. Note that the algorithm works in the same way if a node has $\infty$ cost.
	
	Another interesting special case is when a node set $V'\subseteq V$ is given, where it is possible to change the preferences. In other words, there are some nodes $v\in V\setminus V'$, where we cannot alter the preference list. This special version can be solved by choosing $c^*(v)=\infty$ for any $v\in V\setminus V'$ and applying Algorithm \ref{alg:mincost}. (Note that if the minimum cut is infinite, the original problem is not feasible.)

	\subsection{Minmax theorem} \label{subsec:minmax}
	
	In the previous section, it was established that the minimum eliminative set of nodes is equivalent to a minimum cut in a specific auxiliary graph denoted as $G^*$. An $s$-$t$ path in $G^*$ can be transformed into a blocking structure similarly to the method demonstrated in the proofs of Lemma \ref{lem:min_cut=min_good_set} and Claim \ref{clm:no_blocking_inandonlyif_no alternating}. Thus, an $s$-$t$ flow in $G^*$ can be converted into some blocking structure. By directly applying the well-known max-flow min-cut theorem to this graph, we get that the size of the minimum eliminative set is equal to the number of the obtained blocking structures. 
	In the following, we present a better-formulated minmax theorem for Problem \ref{prob:inverse_bipartite_with_maxmatching} with cost function $c\equiv 1$.  For a general integer cost function, a similar result can be proven in the same manner. 
	
	Let $(G, M, <, \mathbbm{1})$ be an instance of Problem \ref{prob:inverse_bipartite_with_maxmatching}, where $M$ is a maximum size matching. Let us consider a blocking structure $R=\langle v_1, v_2, \dots v_k \rangle$ in $G_{M}$, where $v_i\neq v_j$ holds for any $i\neq j, (i,j)\neq (1,k)$. Note that if $R$ is a blocking cycle, then $v_1=v_k$ holds. We will say that a structure $R$ \textit{covers} the following nodes.
	\begin{equation}
		C(R)=\{v_i\in V(M)\cap V(R) \mid v_{i-1}v_i \text{ or } v_iv_{i+1} \text{ is linked to } v_i\}
	\end{equation} 
	If there is no internal blocking edge, the blocking structure $R$ is eliminated by a matched node that has a linked edge from $R$. 
	Therefore, to eliminate a blocking structure without internal blocking edges, at least one of its covered nodes must be part of the eliminative set. 
	When internal blocking edges are present, an eliminative set has to include more than one node from $R$ to eliminate it.  
	Let us denote the number of blocking edges in $R$ by $B(R)$. Let $w(R)$ be the minimum number of nodes that eliminate a blocking structure $R$. It is straightforward to verify the following. 
	\begin{equation*}
		w(R)=\begin{cases}
			B(R), &\text{if $R$ is a cycle} \\
			B(R), &\text{if $R$ is a path and one endpoint is unmatched} \\
			B(R)-1, &\text{if $R$ is a path with no unmatched node} \\
		\end{cases}
	\end{equation*}
	
	In conclusion, let $\mathcal{R}$ be  a set of blocking structures in $G_M$, such that $C(R)\cap C(R')=\emptyset$ for any $R, R'\in \mathcal{R}$. Since they cover different nodes, only distinct nodes can eliminate them. Therefore, at least $\sum_{R\in \mathcal{R}} w(R)$ nodes must be part of an eliminative set. We will demonstrate that this is strict by proving the following theorem.
	
	\begin{thm} \label{thm:minmax}
		Let $(G, M, <, \mathbbm{1})$ be an instance of Problem \ref{prob:inverse_bipartite_with_maxmatching}. 
		Then, the size of the minimal eliminative set is equal to the following maximum.
		\begin{equation}\label{eq:minmax_c=1}
			\displaystyle \max\left\{\sum_{R\in \mathcal{R}} w(R) \mid \mathcal{R} \text{ is a set of blocking structures, } C(R)\cap C(R')=\emptyset \quad \forall R, R'\in \mathcal{R}\right\}
		\end{equation}
	\end{thm}
	
	\begin{proof}
		
		In previous observations, we established that the expression \ref{eq:minmax_c=1} is a lower bound for the minimum size eliminative set. To prove the theorem, it is enough to find an eliminative set and disjoint blocking structures for which the equality holds. For this purpose, the min-cut model of Problem \ref{prob:inverse_bipartite_with_maxmatching} is used. First, we will show that an integer flow in the auxiliary graph is equivalent to a set of disjoint blocking structures in $G_M$. 
		
		\begin{claim}\label{lem:maxflow=maxdual}
			Let $x$ be an integer $s$-$t$ flow of value $k$. Then there is a set of blocking structures $\mathcal{R}$, such that $C(R)\cap C(R')=\emptyset$ for any  $R, R'\in \mathcal{R}$ and $\sum_{R\in \mathcal{R}} w(R)\geq k$.
		\end{claim}
		\begin{claimproof}
			Since $x$ is an integer $s$-$t$ flow, it consists of $k$ $st$-paths along with some directed cycles. Let us denote these paths by $P_1, P_2, \dots P_k$.
				For any path $P_i$, an alternating walk between $X'_S$ and $X'_T$ can be constructed in the transformed problem similarly as in the proof of Lemma \ref{lem:min_cut=min_good_set}. 
				Then, the obtained walks are equivalent to alternating walks by replacing every node in the walk with the original one. 
				
				Therefore, $P_1, P_2 \dots P_k$ are equivalent to $k$ alternating walks $P'_1, P'_2 \dots P'_k$ that start or end with a blocking edge. The opposite end of each walk is either a blocking edge or an unmatched node.
			We refer to the union of the edges in them as $\mathcal{E}$.
			If $P'_i$ contains an edge $uv$ that is linked to $u$ and $u\in T$, then $P'_i$ contains $su_b$ or $m_{uv}u$. Similarly, if $P'_i$ contains an edge $uv$ that is linked to $v$ and $v\in S$, then $P_i$ contains $v_bt$ or $vm_{uv}$. Since the capacities of these edges are $1$, every node is linked to at most two edges in $\mathcal{E}$. 
			
			Let us consider a node $u$ that is linked to two edges from $\mathcal{E}$ and denote these edges by $uv$ and $uv'$. One of these edges, called $uv$, is the starting blocking edge of an alternating walk denoted as $P'_i$. Consequently, $u$ is an internal node  within a different alternating walk $P'_j$.  
			\begin{align*}
				P'_i &= \langle u, v, u^i_{1}, v^i_{1}, u^i_{2}, \dots u^i_{l}, v^i_{l} \rangle \\
				P'_j &= \langle u^j_{1}, v^j_{1}, u^j_{2} \dots u^j_{r}=u, v^j_{r}=v' \dots u^j_s, v^j_s \rangle
			\end{align*} 
			
			The following two new alternating walks are established.
			The first one $P''_i$ follows $P'_j$ until reaching node $u$, at which point $uv'$ is removed and $P''_i$ continues along $uv$ on the walk $P'_i$. 
			Let us consider the case when there is an internal blocking edge in the remaining walk $P'_j$ after the node $u$. Meaning there is an index $r+1\leq q' < s$, such that $u^j_{q'}v^j_{q'}$ is a blocking edge in $P'_j$. Then, $P''_j$ starts in the first blocking edge and follows the alternating walk $P'_j$ until reaching the end.
			Otherwise, the other obtained alternating walk $P''_j$ is an empty walk.
			Thus, we get the following blocking walks
			\begin{align*}
				P''_i &= \langle u^j_{1}, v^j_{1}, u^j_{2} \dots u^j_{r}=u, v, u^i_{1}, v^i_{1}, 	u^i_{2}, \dots u^i_{l}, v^i_{l} \rangle \\
				P''_j &= \langle u^j_{q}, v^j_{q}, u^j_{q+1} \dots u^j_s, v^j_s \rangle \text{ or }P''_j=\emptyset,
			\end{align*} 
			where $u^j_{q}v^j_{q}$ is a blocking edge and  $u^j_{q'}v^j_{q'}$ is not blocking for any $r+1\leq q' < q$.
			
			After creating $P''_i$ and $P''_j$ from $P'_i$ and $P'_j$, it can be easily confirmed that 
			\begin{equation*}
				w(P'_i)+w(P'_j)=w(P''_i)+w(P''_j)
			\end{equation*}
			holds. Repeating the merging procedure, we eventually get that there is no two edges within the union of $\{P''_1, P''_2\dots P''_k\}$ that are linked to the same node. 
			Furthermore, the value of the flow was $k$ and $w(P_i)\geq 1$ for each $i\in\{1,2\dots k\}$. Therefore, we have the following. 
			\begin{align*}
				\displaystyle \sum_{1\leq i \leq k} w(P''_i) &= \sum_{1\leq i \leq k} w(P'_i) \geq k \\
				C(P''_i)\cap C(P''_j)&=\emptyset \qquad \forall i,j\in \{1,2,\dots k\}
			\end{align*}
			Finally, the blocking structures are established in the following manner using the obtained alternating walk. If a walk $P''_i$ contains a cycle with a blocking edge, then this cycle is deleted from the walk and serves as a blocking structure itself. The other cycles without blocking edges are also deleted. The remaining walk is simplified by deleting the matched nodes from the ends that are not connected to a blocking edge. (The resulting walk is a blocking path.) Let us denote these blocking structures by $R_1, R_2, \dots R_l$. By the formation of these blocking structures, we get the following. 
			\begin{equation*}
				\displaystyle \sum_{1\leq i \leq k} w(R_i) = \sum_{1\leq i \leq k} w(P''_i) \geq k 
			\end{equation*}
			Therefore, $R_1, R_2, \dots R_l$ form a set of blocking structures that  satisfies the conditions of the lemma. 
		\end{claimproof}
		
		Due to well-know max-flow min-cut theorem, the minimum cut in $G^*$ is equal to the maximum integer flow. By Lemma \ref{lem:min_cut=min_good_set}, the minimum cut is equivalent to the minimum size eliminative set of nodes. According to Claim \ref{lem:maxflow=maxdual}, the maximum flow provides a set of blocking structures that meet the conditions of  \eqref{eq:minmax_c=1}, and the equation holds. This finishes the proof of Theorem \ref{thm:minmax}.
	\end{proof}
	
	For a positive, integer cost function, the following theorem can be proven similarly. 
	For a set of blocking structures $\mathcal{R}$, let $\tilde{C}_{\mathcal{R}}(v)$ denote the number of blocking structures $R$ in $\mathcal{R}$, such that $v\in C(R)$ for any $v\in S\cup T$. 
	\begin{thm}
		Let $(G, M, <, c)$ be an instance of Problem \ref{prob:inverse_bipartite_with_maxmatching}. 
		Then, the cost of the minimal eliminative set is equal to the following maximum
		\begin{equation}\label{eq:minmax}
			\displaystyle \max\left\{\sum_{R\in \mathcal{R}} w(R) \mid R \text{ is a blocking structure, } \tilde{C}_{\mathcal{R}}(v)\leq c(v) \text{ for any } v\in S\cup T \right\}
		\end{equation}
	\end{thm}

	\section{Conclusion and open questions}
	We showed that the Inverse Popular Matching problem is NP-hard, even if the cost function $c\equiv 1$ is uniform and the input matching is perfect. In this scenario, the vertex cover problem is reduced to the problem. 
	Furthermore, we established that the inverse popular matching problem remains NP-hard in a bipartite graph with a uniform cost function and maximum degree of $7$. Our proof relies on the NP-hardness of the $1$-in-$3$-SAT$+$ problem and the construction of an auxiliary graph.
	Finally, we presented a polynomial time algorithm to determine the minimum cost of an eliminative set in bipartite graphs if the desired matching is maximal. First, we transformed the problem into an equivalent version with linked edges. This transformation was fundamentally based on duplicating specific nodes and showing that a minimal linked cut included only one instance from each pair of replicated nodes. Subsequently, we created a flow graph and showed that the minimum cut of it is equivalent to the minimum cost linked cut in the transformed problem. Finally, using the above-mentioned flow model, we established a minmax characterization for an integer cost function. 
	
	We conclude with open questions that we hope will inspire further study and potentially lead to discoveries in this field. In our paper, we define a preference modification as an entire rearrangement. Is the problem polynomial if a predefined cost is associated with swapping two consecutive elements in a preference list? Our goal was to make a fixed matching popular. Can we solve the problem with alternative goal variants, such as modifying the preferences to ensure the existence of a popular matching that includes particular edges?
	The linked cut problem may be analyzed independently, without reference to instances of the Popular Matching problem. Consider an arbitrary bipartite graph with a fixed matching, where each non-matching edge is linked to one, both, or neither of its endpoints. A linked cut between two predetermined disjoint node sets is defined as in \ref{subsec:bipartite_transformed_problem}. Is it possible to solve the minimum cost linked cut problem in general? Furthermore, can the problem be addressed without a matching by identifying a linked cut $\goodset$ that eliminates all paths from $X_S$ to $X_T$ in the graph $G_{\goodset}$?
	
	\subsection*{Acknowledgement}
	This research has been implemented with the support provided by the Ministry of Innovation and Technology of Hungary from the National Research, Development and Innovation Fund, financed under funding schemes  ELTE TKP 2021-NKTA-62 and STARTING\_25 (ID: STARTING 153002).
	
	The authors would like to acknowledge the valuable
	suggestions of the anonymous reviewers.
	
	\printbibliography
\end{document}